\documentclass[english,a4paper,cleveref,notab,nolineno]{socg-lipics-v2021}
\usepackage{tcolorbox}
\tcbuselibrary{breakable}
\usepackage{amsmath}
\usepackage{graphicx}
\usepackage{mathtools}
\usepackage{amssymb}
\usepackage{amscd}
\usepackage{amsthm}
\usepackage{eucal}
\usepackage{flafter}
\usepackage{tikz-cd}
\usepackage{algorithmic}
\usepackage{makecell}
\usepackage{makecell}
\usepackage{float}
\usetikzlibrary{fit}
\usetikzlibrary{arrows.meta}
\usetikzlibrary{shapes.geometric}
\usetikzlibrary{positioning}
\usetikzlibrary{calc}
\usepackage{blkarray}
\usepackage{booktabs}
\usepackage{multirow}
\usepackage{mathdots}
\usepackage{float}
\usetikzlibrary{decorations.pathreplacing}
\usepackage[algoruled,lined, boxed, noend]{algorithm2e}
\SetKwInOut{Input}{Input}
\SetKwInOut{Output}{Output}
\DeclareMathSymbol{\minus}{\mathbin}{AMSa}{"39}

\newtcolorbox{importantbox}{
    colback=orange!5,
    colframe=orange!70!black,
    fonttitle=\bfseries,
    title=Key Insight,
    breakable
}

\newtcolorbox{notebox}{
    colback=blue!5,
    colframe=blue!50!black,
    fonttitle=\bfseries,
    title=Note,
    breakable
}

\hideLIPIcs

\newcommand{\cancel}[1]{}

\usepackage{soul,hyperref}
\usepackage[normalem]{ulem}

\DeclareMathOperator{\im}{im}

\DeclareMathOperator{\rk}{rank}
\DeclareMathOperator{\gr}{gr}
\DeclareMathOperator{\coker}{coker}

\newcommand{\N}{\mathbb{N}}
\newcommand{\id}{\text{id}}
\newcommand{\bker}{\mathrm{kerB}\hspace{1pt}}

\newcommand{\field}{\Bbbk}

\newcommand{\icx}{{\sf cx}}
\newcommand{\ilx}{{\sf lx}}

\newcommand{\lex}{\mathrm{lex}}
\newcommand{\colex}{\mathrm{colex}}

\newcommand{\xtwoheadrightarrow}[2][]{%
  \xrightarrow[#1]{#2}\mathrel{\mkern-14mu}\rightarrow
}

\definecolor{gradeG}{RGB}{0,0,0}       % Black
\definecolor{gradeUpset}{RGB}{220,0,0}   % Red
\definecolor{gradeReduce}{RGB}{0,0,220}  % Blue

\def\id{\mathsf{id}}

\nolinenumbers

\title{An Optimal Algorithm for Computing Minimal Homology Presentation and Resolution in $2$-parameter}
\titlerunning{Optimal Algorithm for Minimal Homology Presentation and Resolution in $2$-parameter}
\author{Tamal K. Dey}{Department of Computer Science, Purdue University, West Lafayette, USA}{tamaldey@purdue.edu}{https://orcid.org/0000-0001-5160-9738}{}

\author{Maksim Lavrenko}{Department of Computer Science, Purdue University, West Lafayette, USA}{mlavrenk@purdue.edu}{https://orcid.org/0009-0006-5830-8974}{}

\author{Saayan Mukherjee}{Department of Computer Science, Purdue University, West Lafayette, USA}{mukher134@purdue.edu}{}{}

\authorrunning{T. Dey, M. Lavrenko, S. Mukherjee}

\Copyright{Tamal K. Dey, Maksim Lavrenko, and Saayan Mukherjee}


%TODO mandatory; please add comma-separated list of keywords

\funding{This research was partially supported by the National Science Foundation under 
 CCF-2437030 and DMS-2301360.}

\category{}%optional, e.g. invited paper

\supplement{}%optional, e.g. related research data, source code, ... hosted on a repository like zenodo, figshare, GitHub, ...
\EventEditors{}
\EventLongTitle{43rd International Symposium on Computational Geometry (SoCG 2027)}
\EventShortTitle{SoCG 2027}
\EventAcronym{SoCG}
\EventYear{2027}
\EventDate{June 21--25, 2027}
\EventLocation{Indian Institute of Science, Bengaluru, India}
\SeriesVolume{}
\ArticleNo{XX}

\begin{document}

\maketitle

\begin{abstract}
Algorithms for computing minimal homology presentations from input chain complexes in $2$-parameter are known to run in cubic time $O(n^3)$, where $n$ is the largest rank of the input free chain modules in three consecutive degrees defining the homology.
We show that these presentations and their extension to resolutions can be computed in time $\Theta(n^\omega)$, assuming multiplication of two $n\times n$ matrices over a field
$\field$ has optimal time complexity
$\Theta(n^\omega)$ for $2 < \omega < 2.373$. 
For this we present an $O(n^\omega)$ algorithm for computing a minimal presentation (and resolution). 
Then, we establish that matrix multiplication can be done in
the time needed to compute a minimal presentation for a free chain complex
whose modules have rank at most $2n+1$, plus $O(n^2)$.
Our algorithm builds on two recent algorithms, one for the two-order matrix reduction using both 
lexicographic and colexicographic sorting of its columns by Bauer, Lenzen, and
Lesnick, and the other for computing a kernel basis in $1$-parameter 
in matrix multiplication time by
Morozov and Skraba.
Our implementation uses sparse left-to-right column reductions over $\mathbb{F}_2$.
It generally outperforms a state-of-the-art software package \textsc{mpfree} for both presentations and resolutions in homology degrees $2$ and $3$, runs slower than \textsc{mpfree} in degree $1$, and outperforms another software package \textsc{2pac} on most of the reported resolution benchmarks.
\end{abstract}

\section{Introduction}
\label{sec:introduction}

Given a chain complex $C_{p+1}\stackrel{d_{p+1}}\rightarrow C_p\stackrel{d_{p}}\rightarrow C_{p-1}$ filtered over $\N^d$, computing a representation of its homology module $H_p=\ker d_p/\im d_{p+1}$ is a fundamental problem in topological data analysis (TDA). The chain complex is often given by a multifiltration of a simplicial complex. We take homology with coefficients in a field $\field$. We assume that the three input chain modules are finite-rank free modules over \(A=\field[t_1,\ldots,t_d]\) with fixed homogeneous bases. The differentials have degree zero and satisfy \(d_p d_{p+1}=0\). For chain complexes filtered by $1$-parameter $\N$, the algebraic structure of such a homology module is well behaved and a complete discrete invariant called a persistence diagram (barcode) can be computed with the well-known persistence algorithm efficiently~\cite{edelsbrunner2002topological,edelsbrunner2010computational,zomorodian2004computing}. In fact,
several optimizations~\cite{BKR14,BKRW14,BMGHKR24,deSMV11,gudhi:urm} have been proposed to speed up the computation. The same cannot be asserted about $d$-parameter (multiparameter) persistence
when $d\geq 2$ mainly because it does not admit `nice' barcodes. 

In the absence of `nice' barcode decompositions, researchers
in TDA have focused on an intermediate construct called a (free) {\em presentation} of the homology module
$H_p$, which expresses $H_p$ as the cokernel of a morphism $f$ between two free modules
$F_1\stackrel{f}\rightarrow F_0\twoheadrightarrow H_p$.  
Computing a presentation matrix $[f]$ from input matrices 
$[d_p]$ and $[d_{p+1}]$ representing the input chain complex
becomes important in TDA because other invariant structures such as indecomposable decompositions~\cite{DJK25,DX22}, generalized barcodes~\cite{BOO25,DKM22,KM21}, (co)Limits~\cite{DL26} often
use presentations as input. Presentations (resolutions) are not unique, though they can be made unique up to graded isomorphism for minimal presentations which require the ranks of the free modules to be minimum.
By Hilbert's syzygy theorem, a minimal presentation of $H_p$ can be extended to a (free) \emph{minimal resolution} of length at most $d$ and can be written as $0 \to F_d \xrightarrow{f_d} \cdots \xrightarrow{f_3} F_2
  \xrightarrow{f_2} F_1 \xrightarrow{f_1=f} F_0
  \twoheadrightarrow H_p$, where the $F_i$s are free.
Such a minimal presentation (resolution) is sought after because counting the homogeneous basis elements of each free module grade by grade gives the corresponding {\em Betti tables}~\cite{MS25,OS24}, which are discrete invariants of the homology module $H_p$.

Computing (minimal) presentations and resolutions efficiently is a formidable challenge in TDA.
Even in $2$-parameter, efficient algorithm design for computing presentations and resolutions
is a recent endeavor. Starting with the pioneering work of Lesnick and Wright~\cite{lensickwright}, researchers
in TDA have come up with various algorithms and associated software that work well in practice.
They include \textsc{rivet} software based on~\cite{lensickwright}, \textsc{mpfree} software~\cite{MPFREE} based on~\cite{FK19,FKR23, Kerber2020FastMP}, \textsc{2pac} software~\cite{2pac} based on~\cite{BLL23} and \textsc{multipers} software based on~\cite{LS24}.

Despite such advances for computing presentations in $2$-parameter, the algorithmic complexity
for the problem is not settled. 
The Lesnick-Wright algorithm and all others following it have a cubic time complexity,
that is, if $n=\max\{\rk C_{p-1}, \rk C_p, \rk C_{p+1}\}$, 
these algorithms run in $O(n^3)$ time for $p$-th homology $H_p$, $p > 0$.
We show that minimal presentations and minimal resolutions for homology modules in $2$-parameter can be computed in $O(n^\omega)$ time where $2 < \omega < 2.373$ is the matrix multiplication exponent.
We also show that computing a minimal presentation from a free bigraded chain complex is at least as hard as matrix multiplication, yielding an optimal bound of \(\Theta(n^\omega)\) under the stated assumption on matrix-multiplication complexity.
Interestingly, we note that such optimality is not known in $1$-parameter  because the non-trivial lower bound following the result of~\cite{EP14} is derived in terms of the rank computation of matrices instead of their multiplications.

The algorithm draws upon a recent algorithm by Bauer, Lenzen, and Lesnick~\cite{BLL23}
that can be leveraged to compute a graded basis of the kernel of a bigraded matrix by two $1$-parameter reductions under total orders on its rows and columns.
By conducting these $1$-parameter reductions in matrix multiplication time 
with the recent algorithm by Morozov and Skraba~\cite{MorozS25}, we obtain an algorithm
for computing a bigraded kernel basis in matrix multiplication time. We use this kernel basis 
computation to compute a presentation, its minimization, and its extension to a minimal resolution.
Then, we show a matching lower bound for the problem by reducing the matrix multiplication
problem to the problem of computing a minimal presentation/resolution.
Our implementation of the algorithm shows that it generally outperforms the two state-of-the-art software packages
\textsc{mpfree}~\cite{MPFREE} and \textsc{2pac}~\cite{2pac} 
in homology dimensions 2 and 3 and runs slower than \textsc{mpfree} in dimension 1.

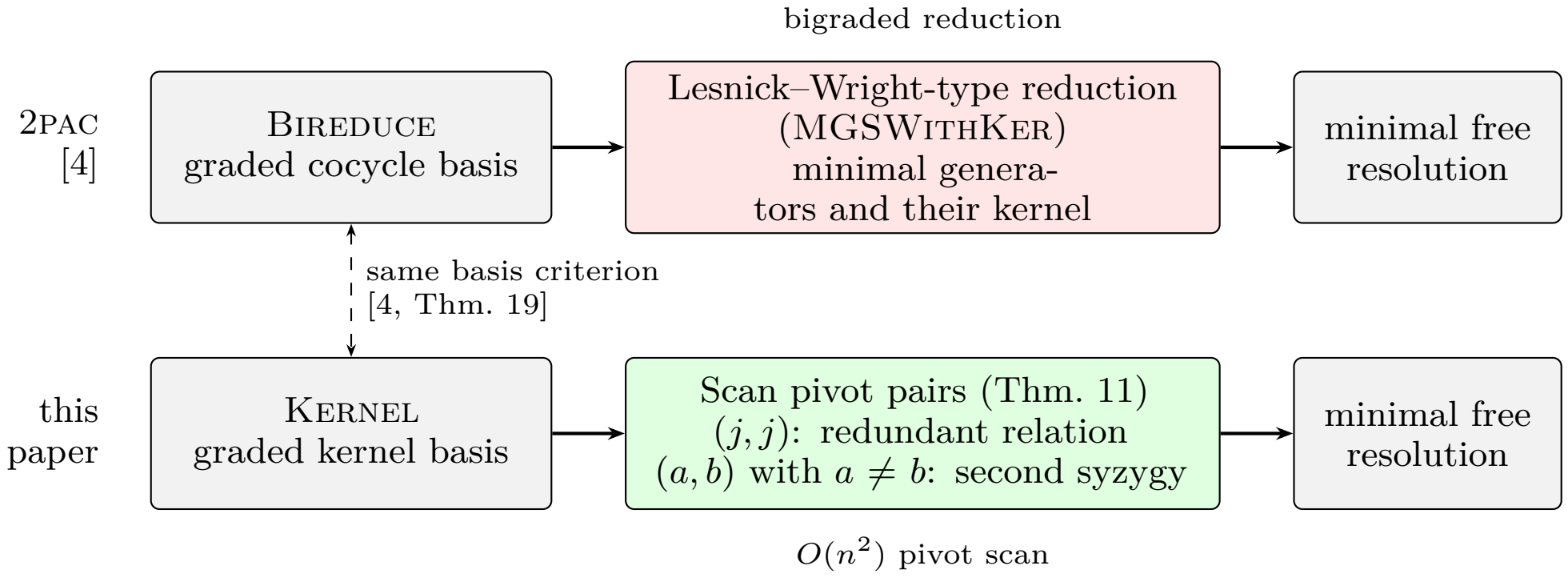
\begin{figure}[t]
\centering
\begin{tikzpicture}[
  node distance=5mm and 6mm,
  box/.style={draw,rounded corners=2pt,align=center,font=\footnotesize,
              minimum height=1.25cm,text width=3.1cm,inner sep=3pt},
  outbox/.style={box,text width=2cm},
  arr/.style={-{Stealth[length=4pt]},thick},
  note/.style={font=\scriptsize,align=center}
]

% 2pac
\node[box,fill=gray!10] (b1)
  {\textsc{Bireduce}\\graded cocycle basis};
\node[box,fill=red!10,right=of b1,text width=4.7cm] (b2)
  {Lesnick--Wright-type reduction\\(\textsc{MGSWithKer})\\
   minimal generators and their kernel};
\node[outbox,fill=gray!10,right=of b2] (b3)
  {minimal free resolution};

% This paper
\node[box,fill=gray!10,below=11mm of b1] (o1)
  {\textsc{Kernel}\\graded kernel basis};
\node[box,fill=green!12,right=of o1,text width=4.7cm] (o2)
  {Scan pivot pairs (Thm.~\ref{thm:pivot-pairs})\\
   $(j,j)$: redundant relation\\
   $(a,b)$ with $a\ne b$: second syzygy};
\node[outbox,fill=gray!10,right=of o2] (o3)
  {minimal free resolution};

\draw[arr] (b1) -- (b2);
\draw[arr] (b2) -- (b3);
\draw[arr] (o1) -- (o2);
\draw[arr] (o2) -- (o3);

\node[left=3mm of b1,font=\footnotesize,align=right]
  {\textsc{2pac}\\\cite{BLL23}};
\node[left=3mm of o1,font=\footnotesize,align=right]
  {this\\paper};

\draw[dashed,{Stealth[length=3pt]}-{Stealth[length=3pt]}]
  (b1) -- node[right,note,align=left]
  {same basis criterion\\\cite[Thm.~19]{BLL23}} (o1);

\node[note,above=1mm of b2] {bigraded reduction};
\node[note,below=1mm of o2] {$O(n^2)$ pivot scan};
\end{tikzpicture}
\caption{To select relations, \textsc{2pac} uses a bigraded reduction and our algorithm scans pivot pairs.}
\label{fig:2pac-compare}
\end{figure}

\begin{figure}[t]
\centering
\resizebox{\linewidth}{!}{%
\begin{tikzpicture}[
  node distance=4mm and 5mm,
  mystep/.style={
    draw, rounded corners=2pt, align=center, font=\footnotesize,
    minimum height=1.15cm, text width=2.55cm, inner sep=2pt
  },
  reduction/.style={mystep,fill=blue!10},
  scan/.style={mystep,fill=green!12},
  cancelstep/.style={mystep,fill=gray!12},
  io/.style={mystep,draw=none,text width=2cm},
  arr/.style={-{Stealth[length=4pt]},thick},
  cost/.style={font=\scriptsize,text=black!70}
]

% Top row, read from left to right
\node[io] (input)
  {$[d_p]$, $[d_{p+1}]$};

\node[reduction,right=of input] (cycles)
  {\textsc{Kernel}$([d_p])$\\cycle basis $K$};

\node[reduction,right=of cycles] (pres)
  {Express $[d_{p+1}]$ in $K$\\to obtain $[\Pi]$};

\node[reduction,right=of pres] (kernel)
  {\textsc{Kernel}$([\Pi])$\\$\bker([\Pi])$};

% Bottom row, read from right to left
\node[scan,below=13mm of kernel] (pivots)
  {Scan pivot pairs\\(Thm.~\ref{thm:pivot-pairs})};

\node[cancelstep,left=of pivots] (remove)
  {Delete redundant\\relation columns};

\node[cancelstep,left=of remove] (cancel)
  {Cancel equal-grade\\row--column pairs};

\node[io,left=of cancel,text width=2.3cm] (output)
  {$[\Pi]_{\min}$, $[\Pi_2]$,\\Betti tables};

% Arrows between consecutive steps
\draw[arr] (input) -- (cycles);
\draw[arr] (cycles) -- (pres);
\draw[arr] (pres) -- (kernel);
\draw[arr] (kernel) -- (pivots);
\draw[arr] (pivots) -- (remove);
\draw[arr] (remove) -- (cancel);
\draw[arr] (cancel) -- (output);

% The pivot scan also selects the columns used to extract Pi_2
\draw[arr,dashed]
  (pivots.south) -- ++(0,-0.45)
  -| node[pos=0.25,below,cost]
     {Off-diagonal pairs select the columns for $[\Pi_2]$}
  (output.south);

% Costs
\node[cost,above=1mm of cycles]
  {2 reductions, $O(n^\omega)$};
\node[cost,above=1mm of pres]
  {1 reduction, $O(n^\omega)$};
\node[cost,above=1mm of kernel]
  {2 reductions, $O(n^\omega)$};
\node[cost,above right=1mm and 1mm of pivots.north]
  {$O(n^2)$};
\node[cost,above=1mm of remove]
  {$O(n^2)$};
\node[cost,above=1mm of cancel]
  {$O(n^\omega)$};

\end{tikzpicture}%
}
\caption{Computing a minimal free resolution and its graded Betti tables.}
\label{fig:pipeline}
\end{figure}
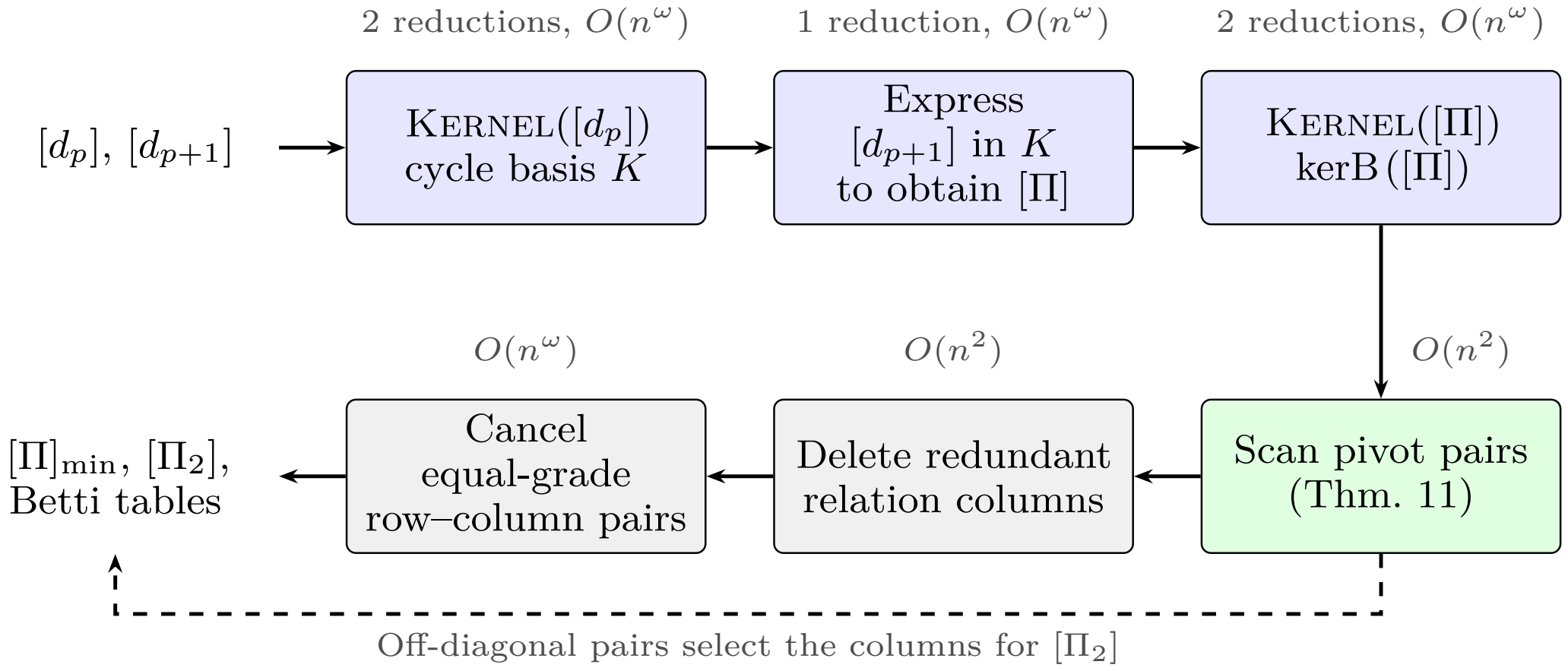

\begin{remark}[Relation to \textsc{2pac}]
The routine \emph{Bireduce} of~\cite{BLL23}
uses two $1$-parameter reductions as our routine \textsc{Kernel}
with the same principle: a kernel basis with pairwise
distinct lexicographic and pairwise distinct colexicographic pivots is a
graded basis~\cite[Theorem~19]{BLL23}. \textsc{2pac} applies it to a coboundary matrix
spanning the coefficient space of the cocycles.
The difference lies in the next step.
To select minimal generators of an
image and compute their dependencies, \textsc{2pac} uses a
Lesnick--Wright reduction~\cite[Algorithm~5]{BLL23}.
We replace it by a scan of the
pivot pairs of the graded kernel basis of the presentation
(Theorem~\ref{thm:pivot-pairs}).
Combining the Morozov--Skraba
reductions~\cite{MorozS25}
for the coordinate
computation and for the cancellation of equal-grade pairs gives the
$O(n^\omega)$ bound, whereas \textsc{2pac} is designed for
clearing~\cite{BKR14} and claims no subcubic bound.
Figure~\ref{fig:2pac-compare} illustrates this comparison and Figure~\ref{fig:pipeline} summarizes our algorithm. 
\end{remark}

\section{Homology presentation in $2$-parameter}
\label{sec:homology-presentation-in-2-param}

We provide a systematic, step-by-step development for constructing a minimal presentation of the $p$-th homology module $H_p$ of a multi-filtered chain complex indexed over $\mathbb{N}^2$.
We first express homology as the cokernel of a map into the free cycle module, compute the presentation matrix in a homogeneous cycle basis, and also describe how the initial presentation extends to a short resolution. Finally, we give the matrix reduction procedure that minimizes this presentation, yielding the minimal presentation, which is unique up to graded isomorphism.

We work with free bigraded chain modules, which arise from one-critical bifiltrations.
For finite multicritical bifiltrations, the construction of Chach\'olski, Scolamiero, and Vaccarino~\cite{chacholski2014combinatorialpresentationmultidimensionalpersistent} provides a three-term complex of free bigraded modules with the same $p$-th persistent homology.
For a fixed-dimensional simplicial input of description size $s$, the construction of~\cite{BDKRS26} gives an equivalent free chain complex with $O(s)$ generators in $O(s^2)$ time, so our bounds apply with $n=O(s)$.

Let $A = \field[t_1, t_2]$ be the commutative, graded polynomial ring over a field $\field$ representing the persistence algebra for $\mathbb{N}^2$-indexed multiparameter persistence modules. Consider an $\mathbb{N}^2$-graded chain complex of free $A$-modules:
\begin{equation}
    \dots \longrightarrow C_{p+1} \xrightarrow{\quad d_{p+1}\quad } C_p \xrightarrow{\quad d_{p}\quad } C_{p-1} \longrightarrow \dots
    \label{eq:chain-complex}
\end{equation}
where each $C_i$ is a free $A$-module. The $p$-th homology module is canonically defined as the quotient $H_p = \ker d_p / \im d_{p+1}$. Our goal is to derive a minimal presentation for $H_p$.

It is well-known and easy to derive that the map $\Pi$ which is $d_{p+1}$ with its 
codomain restricted to $\ker d_p$
in the following exact sequence
is a presentation of $H_p$.
\begin{equation}\label{eq:lifted}
    C_{p+1} \xrightarrow{\quad \Pi \quad } \ker d_p \xtwoheadrightarrow{\qquad} H_p 
\end{equation}

%{\bf Short Resolution}:
We embed the presentation into a short resolution sequence:
\begin{equation}\label{eq:resolution}
    \ker d_{p+1} \xrightarrow{\quad h \quad} C_{p+1} \xrightarrow{\quad \Pi\quad } \ker d_p \xtwoheadrightarrow{\qquad} H_p
\end{equation}
where $h: \ker d_{p+1} \to C_{p+1}$ is the canonical inclusion map. Since \(\Pi\) is \(d_{p+1}\) with its codomain restricted to \(\ker d_p\), we have \(\ker\Pi=\ker d_{p+1}\). The inclusion \(h\) therefore extends the lifted presentation to the exact sequence in Equation~\eqref{eq:resolution}. 
For $q=p,p+1$, the module $\ker d_q$ is a second syzygy
    of $\coker d_q$. Hence both kernels are 
    free over $A=\field[t_1,t_2]$ by Hilbert's syzygy theorem.
Thus Equation~\eqref{eq:resolution} is a (graded free) resolution of \(H_p\) of length at most two.

\subsection{Matrix Representation}

Let $\mathbb{N}^2$ be the poset equipped with the standard product partial order: for $u = (u_1, u_2)$ and $v = (v_1, v_2)$ in $\mathbb{N}^2$, we write $u \le v$ if and only if $u_1 \le v_1$ and $u_2 \le v_2$.

Let $M$ and $N$ be two finitely generated free $\mathbb{N}^2$-graded modules over $A$.
By fixing finite homogeneous bases $\mathcal{B}_M = \{e_j\}_{j \in J}$ for $M$ and $\mathcal{B}_N = \{\epsilon_i\}_{i \in I}$ for $N$, every element can be tracked via its grading coordinates. Let $\gr(j) \in \mathbb{N}^2$ denote the birth grade of the $j$-th input generator in $M$, and let $\gr(i) \in \mathbb{N}^2$ denote the birth grade of the $i$-th output generator in $N$.

Any degree-preserving $A$-module morphism $f: M \to N$ is completely specified by its action on the generating basis elements, mapping each into a linear combination that respects the partial order of $\N^2$. 
Let $[f] \in \field^{|I| \times |J|}$ denote a field-coefficient representation matrix where
the entry $[f][i,j] \in \field$ captures the scalar coefficient for linear transformation of generator $e_j$ to $\epsilon_i$.
Due to the degree-preserving nature of the morphism $f$, the matrix elements are constrained by the partial order of $\mathbb{N}^2$ giving $[f][i,j] = 0$ whenever $\gr(i) \not\le \gr(j)$ and
\begin{equation}
f(e_j)=\sum_{i:\,\alpha_i\le\beta_j}
[f][i,j]\,
t_1^{\beta_{j,1}-\alpha_{i,1}}
t_2^{\beta_{j,2}-\alpha_{i,2}}\,\epsilon_i,
\quad \quad \text{where \(\alpha_i=\gr(i)\) and \(\beta_j=\gr(j)\)}
\end{equation}
The associated coefficient nullspace is thus represented via the nullspace of this field matrix, defined over the field $\field$ as:
\begin{equation}
\ker_\field [f] = \{ x \in \field^{|J|} \mid [f] x = 0 \}
\end{equation}

\section{Connecting kernels of bigraded and totally ordered matrices}

Let $M$ and $N$ be finitely generated free $\mathbb{N}^2$-graded persistence modules.
Let $R = [f] \in \field^{|I| \times |J|}$ be the matrix representing a degree-preserving module morphism $f: M \to N$, where $J$ is the column index set and $I$ is the row index set.

For each \(g\in\mathbb N^2\), the degree-\(g\) component of \(\ker f\) is represented in coefficient coordinates by the subspace \((\ker R)_g\):
\begin{equation}
(\ker R)_g = \{x\in \field^{|J|}\mid Rx=0 \text{ and } x_j = 0
\text{ whenever }\gr(j)\not\le g\}
\end{equation}
These subspaces form an increasing filtration of the nullspace \(\ker R\). The graded kernel \(\ker f\) is identified with \(\bigoplus_{g\in\mathbb N^2}(\ker R)_g\), with structure maps given by the inclusions \((\ker R)_g\hookrightarrow(\ker R)_{g'}\) for \(g\le g'\).

\begin{definition}
    For any $x \neq 0$, define its grade to be the join of the grades of its nonzero components: $\deg_{\mathbb{N}^2}(x) = \bigvee_{x_j \neq 0} \gr(j)$, where $\bigvee$ picks the maximum in each coordinate.
\end{definition}
A vector space basis $\mathcal{B}$ of $\ker R$ is a \emph{graded basis} if and only if for every $g \in \mathbb{N}^2$, the subset of basis elements born at or before $g$ forms a basis for the $\field$-vector space $(\ker R)_g$:
\begin{equation}
\operatorname{span}_\field\left(\{x \in \mathcal{B} \mid \deg_{\mathbb{N}^2}(x) \le g\}\right) = (\ker R)_g
\end{equation}
where $\operatorname{span}_\field(\cdot)$ denotes the standard linear span using coefficients from the field $\field$.

Let $I$ and $J$ be the row and column index sets of $R$,
respectively.
Equip $I$ and $J$ with total orders, denoted
by $\preceq$ and $\preceq'$, respectively.
List the row indices $i_1,\ldots,i_{|I|}$ in order $\preceq$ and the column indices $j_1,\ldots,j_{|J|}$ in
order $\preceq'$.
Let $\pi_I$ and $\pi_J$ denote the reindexing maps induced by the total orders $\preceq$ on $I$ and $\preceq'$ on $J$, respectively.
\[
\pi_I\colon\{1,\ldots,|I|\}\to I,\ a\mapsto i_a,
\quad
\pi_J\colon\{1,\ldots,|J|\}\to J,\ b\mapsto j_b.
\]
Thus $\pi_I(a)$ and $\pi_J(b)$ are the original indices
of the row at position $a$ and the column at position $b$,
respectively. 
The grades of $a$ and $\pi_I (a)$ remain unchanged (similarly for $\pi_J$).

The reordered matrix \(R_{\preceq,\preceq'}\in \field^{|I| \times |J|}\) is defined by $(R_{\preceq,\preceq'})[a, b]=R[\pi_I (a),\pi_J (b)]$. The linearized coefficient nullspace \(\ker R_{\preceq,\preceq'}\) has an increasing filtration by column prefixes. For each \(h\in\mathbb N\), the \(h\)-th filtration subspace is given by:
\begin{equation}
(\ker R_{\preceq, \preceq'})_h = \{ y \in \field^{|J|} \mid R_{\preceq, \preceq'} y = 0 \text{ and } y_b = 0 \text{ whenever } b \not\le h\}
\end{equation}

\begin{proposition}[Isomorphism and Correspondence]
Let $\Phi\colon \field^{|J|}\to \field^{|J|}$ be the linear map
defined by $(\Phi(x))_b=x_{\pi_J(b)},\,\, b=1,\ldots,|J|$.
\begin{enumerate}
    \item \textbf{Vector Space Isomorphism:} The map $\Phi$ restricts to an isomorphism of ungraded $\field$-vector spaces between nullspaces $\ker R$ and $\ker R_{\preceq, \preceq'}$.
    \item \textbf{Graded Basis Correspondence:} Let $\mathcal{B}_{\preceq}$ be a basis of $\ker R_{\preceq, \preceq'}$.
    The pullback set $\mathcal{B} = \Phi^{-1}(\mathcal{B}_{\preceq})$ constitutes a valid graded basis for the $\mathbb{N}^2$-graded kernel $\ker R$ if and only if for every $g \in \mathbb{N}^2$, the homogeneous subspace $(\ker R)_g$ is contained within the $\field$-linear span of the pulled-back basis elements bounded by $g$:
    \begin{equation}
    (\ker R)_g \subseteq \operatorname{span}_\field\left(\left\{ \Phi^{-1}(y) \mid y \in \mathcal{B}_{\preceq} \text{ and } \bigvee_{y_b \neq 0} \gr(b) \le g \right\}\right)
    \end{equation}
\end{enumerate}
\label{prop:correspondence}
\end{proposition}

\begin{proof}
\noindent\textbf{Proof of Part 1 (Vector Space Isomorphism):}\\
By the definitions of $R_{\preceq,\preceq'}$ and $\Phi$, we have $(R_{\preceq,\preceq'}\Phi(x))_a
=\sum_{b=1}^{|J|}
R[\pi_I(a),\pi_J(b)]x_{\pi_J(b)}
=(Rx)_{\pi_I(a)}.$
Since $\pi_I$ is a bijection, $R_{\preceq,\preceq'}\Phi(x)=0$
if and only if $Rx=0$. Moreover, $\Phi$ is invertible
because it permutes coordinates according to $\pi_J$.
Thus $\Phi$ restricts to an isomorphism of ungraded
$\field$-vector spaces $\Phi|_{\ker R}\colon
\ker R\xrightarrow{\cong}\ker R_{\preceq,\preceq'}$.

\medskip
\noindent\textbf{Proof of Part 2 (Graded Basis Correspondence):}\\
Let $V_g = \operatorname{span}_\field\left(\left\{ \Phi^{-1}(y) \mid y \in \mathcal{B}_{\preceq} \text{ and } \bigvee_{y_b \neq 0} \gr(b) \le g \right\}\right)$ denote the pulled-back subspace bounded by $g \in \mathbb{N}^2$. By definition of $\Phi^{-1}$ and the graded kernel, any vector $y \in \mathcal{B}_{\preceq}$ satisfying $\bigvee_{y_b \neq 0} \gr(b) \le g$ maps to a vector $x = \Phi^{-1}(y)$ whose every support index has grade at most $g$. Because $Rx=0$ by Part~1, $x$ belongs to $(\ker R)_g$. Since $V_g$ is generated entirely by elements of $(\ker R)_g$, the forward inclusion $V_g \subseteq (\ker R)_g$ holds automatically for any choice of $\mathcal{B}_{\preceq}$. Consequently, the equality $V_g = (\ker R)_g$ holds if and only if $(\ker R)_g \subseteq V_g$.

\smallskip 
$(\Longrightarrow)$ Assume $\mathcal{B} = \Phi^{-1}(\mathcal{B}_{\preceq})$ is a valid graded basis for $\ker R$. By definition, the subset of elements in $\mathcal{B}$ whose individual grades are bounded above by $g \in \mathbb{N}^2$ must span the $\field$-vector space $(\ker R)_g$. For any vector $x \in \mathcal{B}$ and its image $y = \Phi(x) \in \mathcal{B}_{\preceq}$, the nonzero coefficients match up to permutation ($x_{\pi_J(b)} = y_b$), meaning $\deg_{\mathbb{N}^2}(x) = \bigvee_{y_b \neq 0} \gr(b)$. Thus, the grading condition $\deg_{\mathbb{N}^2}(x) \le g$ holds if and only if $\bigvee_{y_b \neq 0} \gr(b) \le g$. Collecting this restricted subset and taking its $\field$-linear span yields $V_g = (\ker R)_g$, which directly implies $(\ker R)_g \subseteq V_g$.

\smallskip
$(\Longleftarrow)$ Conversely, suppose the containment $(\ker R)_g \subseteq V_g$ holds for all $g \in \mathbb{N}^2$. Together with the automatic reverse inclusion, this establishes $V_g = (\ker R)_g$. Let $x$ be an arbitrary element in the homogeneous $\field$-vector space
$(\ker R)_g$. By hypothesis, $x$ can be expressed as a $\field$-linear combination of pulled-back elements $x^{(l)} = \Phi^{-1}(y^{(l)})$ where $y^{(l)} \in \mathcal{B}_{\preceq}$ and $\bigvee_{y^{(l)}_b \neq 0} \gr(b) \le g$. Because $\deg_{\mathbb{N}^2}(x^{(l)}) = \bigvee_{y^{(l)}_b \neq 0} \gr(b) \le g$, every basis element participating in the linear combination belongs to the bounded subset $\{x \in \mathcal{B} \mid \deg_{\mathbb{N}^2}(x) \le g\}$. Hence, this subset spans $(\ker R)_g$ as a $\field$-vector space, satisfying the definition of a valid graded basis.
\end{proof}

\begin{proposition}[The Coordinate-Bounding Equivalence]
\label{prop:coordinate-bounding}
Let $\mathcal{B}_{\preceq}=\{y^{(1)},\ldots,y^{(s)}\}$ be a basis of $\ker R_{\preceq,\preceq'}$, and set
$x^{(l)}=\Phi^{-1}(y^{(l)})$ for $l=1,\ldots,s$.
The Graded Basis Correspondence condition
(Proposition~\ref{prop:correspondence}, Part~2) holds if and only if the pulled-back basis satisfies the \emph{coordinate-bounding property}: For every choice of 
$\lambda_1,\ldots,\lambda_s\in \field$ that are not all zero,
\begin{equation}
\deg_{\mathbb{N}^2}\!\left(\sum_{l=1}^{s}\lambda_l x^{(l)}\right)
=
\bigvee_{\lambda_l\ne0}\deg_{\mathbb{N}^2}(x^{(l)}).
\label{eq:new-identity}
\end{equation}
\end{proposition}

\begin{proof}
Let $V_g = \operatorname{span}_\field\left(\left\{ \Phi^{-1}(y) \mid y \in \mathcal{B}_{\preceq} \text{ and } \bigvee_{y_b \neq 0} \gr(b) \le g \right\}\right)$ denote the pulled-back subspace bounded by $g \in \mathbb{N}^2$. Note that by definition of the join operator, any individual column index $b$ in the support satisfies $\gr(b) \le \bigvee_{y_{b'} \neq 0} \gr(b')$. Therefore, if $\bigvee_{y_{b'} \neq 0} \gr(b') \le g$, every support index has grade at most $g$. Thus $V_g \subseteq (\ker R)_g$ holds trivially over the field $\field$.

\medskip
\((\Longrightarrow)\) Assume Graded Basis Correspondence. Take a nonzero combination \(x=\sum_l\lambda_l x^{(l)}\) and set \(g=\deg_{\mathbb N^2}(x)\). Then \(x\in(\ker R)_g\), so the correspondence gives an expansion of \(x\) using only basis vectors with support grade at most \(g\). By uniqueness, this is the original expansion. Hence $\bigvee_{\lambda_l\ne0}\deg_{\mathbb N^2}(x^{(l)})
\le \deg_{\mathbb N^2}(x).$

The reverse inequality follows because the support of \(x\) is contained in the union of the supports of the participating basis vectors. This proves the identity~\eqref{eq:new-identity}.

\((\Longleftarrow)\) Assume the identity~\eqref{eq:new-identity}. Let \(0\ne x\in(\ker R)_g\) and $x=\sum_l\lambda_l x^{(l)}$, which is unique by
Proposition~\ref{prop:correspondence}, Part~1. The identity gives
$
\bigvee_{\lambda_l\ne0}\deg_{\mathbb N^2}(x^{(l)})
=\deg_{\mathbb N^2}(x)\le g.$

Thus every participating basis vector has support grade at most $g$, so \(x\in V_g\). The zero vector also belongs to \(V_g\). Therefore \((\ker R)_g\subseteq V_g\), satisfying the Graded Basis Correspondence.
\end{proof}

Proposition~\ref{prop:coordinate-bounding} characterizes graded bases in any number of parameters; the next theorem records its consequence, which we use in Section~4. 

\begin{theorem}[Graded Basis Reconstruction]
Let $\mathcal{B}_{\preceq}$ be a basis of $\ker R_{\preceq, \preceq'}$.
If the pulled-back basis \(\mathcal B=\Phi^{-1}(\mathcal B_{\preceq})\) satisfies the coordinate-bounding identity for every nonzero linear combination of its vectors, then \(\mathcal B\) is a valid graded basis for $\ker R$.
\label{thm:basis-reconstruction}
\end{theorem}

\begin{proof}
Combine Proposition~\ref{prop:coordinate-bounding} and Proposition~\ref{prop:correspondence}, Part 2.
\end{proof}

\section{Computing kernels with matrix reductions}
\subsection{Kernels of totally ordered matrices}

For all matrices that we work with, we use the
following standard conventions: we denote the $j$-th column vector of our matrix as $(\cdot)[:, j]$ and the $i$-th row vector as $(\cdot)[i, :]$.
The columns and rows of these matrices are bigraded meaning that each row $i$ and each column $j$ admit grades $\gr(i)\in \N^2$ and $\gr(j)\in \N^2$ respectively.
Let $R_{\preceq, \preceq'} \in \field^{m\times r}$ represent the bigraded field coefficient matrix whose row vectors $R_{\preceq, \preceq'}[i,:]$ are totally ordered by $\preceq$ and whose column vectors $R_{\preceq, \preceq'}[:,j]$ are totally ordered by $\preceq'$ on their underlying generator grades, where every entry is a scalar from $\field$.
The $\ker R$ and $\ker R_{\preceq,\preceq'}$ are identified by a permutation of the column coordinates (Proposition~\ref{prop:correspondence}, Part 1). In
coefficient coordinates, $(\ker R)_g$ consists of nullspace vectors supported on columns whose grades are coordinatewise at most $g$. The $1$-parameter filtration restricts support to prefixes of the
chosen column order.
As observed by Bauer, Lenzen and Lesnick~\cite{BLL23}, a graded basis of
$\ker R$ can be computed using two $1$-parameter reductions; we use the following variant.
The first reduces the
ordered coefficient matrix. The second reduces the resulting nullspace basis matrix, keeping its column order and using a different row order.
In the first pass, we also recover the change-of-basis matrix $V$ within the bound stated below using the method of Morozov and Skraba~\cite{MorozS25}.

Depending on whether the matrix nullspace $\ker R_{\preceq,\preceq'}$ is required, the algorithm can optionally return the column transformations in an auxiliary matrix $V \in \field^{r \times r}$. This optional tracking behavior is formalized via the boolean flag $\sf{Vflag}$ in Algorithm~\ref{alg:persistence_optional}.

\begin{algorithm}[H]
\SetAlgoLined
\caption{{\sc OneParamKer}($R_{\preceq,\preceq'}$,$\sf Vflag$)}
\label{alg:persistence_optional}
\KwIn{A totally ordered graded matrix $R_{\preceq,\preceq'}$ over $\field$.}
\KwOut{The reduced matrix $\widetilde R_{\preceq,\preceq'}$ and optionally the matrix $V$.}
\BlankLine
Compute the matrix decomposition $\widetilde R_{\preceq,\preceq'}=R_{\preceq,\preceq'} V$ using Morozov--Skraba algorithm~\cite[Algorithm~5]{MorozS25}\;
\KwRet $\widetilde R_{\preceq,\preceq'}$ and if $\sf Vflag$ is true also {\bf return} $V$\;
\end{algorithm}

\begin{remark}
The algorithm of~\cite{MorozS25} is stated for square boundary matrices.
To reduce an $m\times r$ matrix $R$, we apply it to the strictly upper triangular matrix $D=\begin{pmatrix}0&R\\0&0\end{pmatrix}$ of size $(m+r) \times (m+r)$, which satisfies $D^2=0$.
Its first $m$ columns are zero, and its last $r$ columns reduce exactly as the columns of
$R$, so $V_D=\operatorname{diag}(I_m,V_R)$ and the cost is $O((m+r)^\omega)$.
\end{remark}

When ${\sf Vflag} = \text{\tt true}$, the reduction process guarantees $R_{\preceq, \preceq'} \cdot V = \widetilde{R}_{\preceq, \preceq'}$, which column-slices to $R_{\preceq, \preceq'} \cdot V[:, j] = \widetilde{R}_{\preceq, \preceq'}[:, j]$. 
Let $\mathcal{Z} = \{\, j \mid \text{column } j \text{ is zero in } \widetilde{R}_{\preceq,\preceq'} \,\}$.
It is known that the columns $V[:,j]$, $j \in \mathcal{Z}$, form a basis of the nullspace of $R_{\preceq,\preceq'}$.

\subsection{Reduction algorithm to compute $\ker R$}
\subsubsection{(co)lexicographic orders}

We introduce two distinct matrix denotations for the matrix $R$.
Specifically, we consider two fundamental total orderings on the poset $\mathbb{N}^2$. For any two grades $\boldsymbol{p} = (p^1, p^2)$ and $\boldsymbol{q} = (q^1, q^2)$ in $\mathbb{N}^2$, we define:
\begin{enumerate}
  \item \textbf{Lexicographic Order ($\preceq_{\lex}$):}
  $\boldsymbol{p}\preceq_{\lex}\boldsymbol{q}
  \iff (p^1<q^1)\;\lor\;
  (p^1=q^1\,\land\,p^2\le q^2)$
  \item \textbf{Colexicographic Order ($\preceq_{\colex}$):}
  $\boldsymbol{p}\preceq_{\colex}\boldsymbol{q}
  \iff (p^2<q^2)\;\lor\;
  (p^2=q^2\,\land\,p^1\le q^1)$
\end{enumerate}

In both lexicographic and colexicographic order, we break ties among equal grades with the same fixed rule.
With this assumption, let $R_{\lex, \lex} := R_{\preceq_\lex, \preceq_\lex}$ and $R_{\colex, \lex} := R_{\preceq_\colex, \preceq_\lex}$.
Observe that $R_{\lex, \lex}$ orders both rows and columns in lexicographic order, while $R_{\colex, \lex}$ orders the rows and columns in colexicographic and lexicographic orders, respectively.

\subsection{Computing $\ker R$ using $\ker R_{\preceq,\preceq'}$}

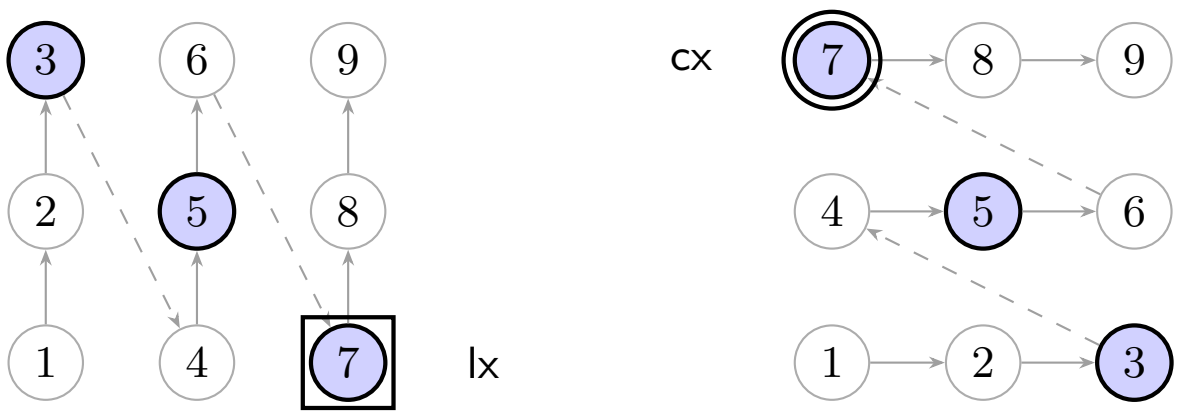
\begin{figure}[tbp]
\centering
\begin{tikzpicture}[
  x=1cm,y=1cm,font=\footnotesize,
  gradept/.style={circle,draw=gray!65,fill=white,
                  minimum size=14pt,inner sep=0pt},
  supportpt/.style={gradept,draw=black,thick,fill=blue!18},
  orderarrow/.style={gray!75,-{Stealth[length=3pt]}}
]

% Draw the same grid in both panels.
% The shaded support consists of (0,2), (1,1), and (2,0).
\foreach \x in {0,1,2}{
  \foreach \y in {0,1,2}{
    \pgfmathtruncatemacro{\lexrank}{3*\x+\y+1}
    \pgfmathtruncatemacro{\colexrank}{3*\y+\x+1}
    \ifnum\numexpr\x+\y\relax=2
      \def\pointstyle{supportpt}
    \else
      \def\pointstyle{gradept}
    \fi
    \node[\pointstyle] (L\lexrank)
      at (\x,\y) {\lexrank};
    \node[\pointstyle] (C\colexrank)
      at ({\x+5.2},\y) {\colexrank};
  }
}

% Arrows follow the numbering from 1 to 9 in each panel.
\foreach \panel in {L,C}{
  \foreach \a/\b in {1/2,2/3,4/5,5/6,7/8,8/9}
    \draw[orderarrow] (\panel\a) -- (\panel\b);
  \foreach \a/\b in {3/4,6/7}
    \draw[orderarrow,dashed] (\panel\a) -- (\panel\b);
}

% Mark the last shaded point in each order.
\draw[thick] (L7.center) +(-0.30,-0.30) rectangle +(0.30,0.30);
\draw[thick] (C7.center) circle[radius=0.32cm];
\node[right=4mm of L7] {$\ilx$};
\node[left=4mm of C7] {$\icx$};

\node[below] at (1,-0.48) {(a) Lexicographic order ($t_1$ first)};
\node[below] at (6.2,-0.48) {(b) Colexicographic order ($t_2$ first)};

\end{tikzpicture}
\caption{The shaded support has lex pivot at $(2,0)$ and colex pivot at $(0,2)$.}
\label{fig:orders}
\end{figure}

Consider a column $R^j=R[:, j]$.
We define 
\begin{eqnarray*}
\ilx(R^j)=\max_{\preceq_\lex}\{i\mid R[i,j]\ne0\},
\qquad
\icx(R^j)=\max_{\preceq_\colex}\{i\mid R[i,j]\ne0\}.
\end{eqnarray*}
In words, $\ilx(R^j)$ and $\icx(R^j)$ are the maximum row indices of nonzero entries in the column $R^j$ w.r.t. the lexicographic and colexicographic orders, respectively.
Figure~\ref{fig:orders} illustrates these pivots, with
purple circles marking the nonzero entries.

Let $V$ be the output auxiliary matrix returned by {\sc OneParamKer}($R_{\lex,\lex}$, {\tt true}) and consider the submatrix $Z := V[:,\mathcal Z]$.
Observe that $Z$ has full column rank because all of its columns are linearly independent.
Also, the grade of a column $Z[:, j] = V[:, j]$ is given by $\gr(j)$ and the grade of a row $Z[i, :]$ is the grade $\gr(i)$ of the column $R_{\lex,\lex}[:, i]$; the inherited column grades are only used to order the columns;
$Z$ need not represent a graded morphism.
In the second reduction, we reduce $Z_{\colex, \lex}$.
After the second reduction, we assign each resulting basis vector the join of the grades of the rows in its support.

\begin{proposition}
Let $\widetilde{Z}$ be the reduced matrix obtained by {\sc OneParamKer}$(Z_{\colex,\lex}, {\tt false})$.
For every pair of columns $j,k$ of $\widetilde Z$, $j\neq k$, we have $
\ilx(\widetilde Z^j)\ne\ilx(\widetilde Z^k)$ and $\icx(\widetilde Z^j)\ne\icx(\widetilde Z^k)$.
\label{prop:lex-colex-uniqueness}
\end{proposition}

\begin{proof}
   Let \(Z\) be the kernel-basis matrix extracted from the first pass. Its columns are linearly independent, and reordering its rows and columns preserves that independence.
   The second call to OneParamKer gives $\widetilde Z = Z_{\colex, \lex} \widetilde V$, with \(\widetilde V\) invertible.
   Thus, every column of \(\widetilde Z\) is nonzero.
   
\begin{claim}
\label{claim:lx-distinct-pivots}
    For every column $j$ of $\widetilde Z$, we have $\ilx(Z^j) = \ilx(\widetilde Z^j)$ (See below).
\end{claim}

Since $Z$ has unique $\ilx$ values for every column, we have $\ilx(\widetilde Z^j) \neq \ilx(\widetilde Z^k)$ for all $j \neq k$.
The claim $\icx(\widetilde Z^j) \neq \icx(\widetilde Z^k)$ for all $j \neq k$ follows from the fact that $\widetilde Z$ has distinct pivots.
\end{proof}

\begin{proof}[Proof of Claim~\ref{claim:lx-distinct-pivots}]
Let $z_1\prec_{\lex}\cdots\prec_{\lex}z_s$ be the indices
of the first-pass zero columns, so that $Z^j=V^{z_j}$.
Since $V$ is invertible and upper triangular in lexicographic order,
$\ilx(Z^j)=z_j$.

The second reduction preserves the column order, so its
transformation matrix $\widetilde V$ is also invertible
and upper triangular.
Expressing $\widetilde Z$ in the row order of $Z$, we have
\[
\widetilde Z^j
=
\widetilde V[j,j] Z^j
+
\sum_{i<j}\widetilde V[i,j]Z^i.
\]
For $i<j$, the column $Z^i$ has lexicographic pivot $z_i\prec_{\lex}z_j$,
so it is zero at every row at or after $z_j$ in lexicographic order.
Since $\widetilde V[j,j]\ne0$, the entry at $z_j$ survives,
and no entry after it is introduced.
Therefore
$
\ilx(\widetilde Z^j)
=
z_j
=
\ilx(Z^j).
$
\end{proof}

Theorem~\ref{thm:tilde-z-is-a-graded-basis-of-kerR}, also appearing as~\cite[Theorem 19]{BLL23}, follows from Proposition~\ref{prop:lex-colex-uniqueness} and Theorem~\ref{thm:basis-reconstruction}.

\begin{theorem}
\label{thm:tilde-z-is-a-graded-basis-of-kerR}
The columns of $\widetilde Z$ constitute a graded basis of $\ker R$.
\end{theorem}

\begin{proof}
By the argument following Algorithm~\ref{alg:persistence_optional}, the columns of $Z$ form a $\field$-basis of $\ker R_{\lex,\lex}$.
With the rows of $\widetilde Z$ expressed in the row order of $Z$, we have $\widetilde Z = Z\widetilde V$.
Since $\widetilde V$ is invertible, the columns of $\widetilde Z$ form another basis of the same nullspace.

By Proposition~\ref{prop:lex-colex-uniqueness}, the values $\ilx(\widetilde Z^j)$ are pairwise distinct,
and the values $\icx(\widetilde Z^j)$ are also pairwise distinct.
Consider a nonzero combination \(x=\sum_j\lambda_j\widetilde Z [:,j]\).
Among the participating columns, the column $j^\star := \arg\max_{\lambda_j\ne0}\ilx(\widetilde Z^j)$ is the only one with a nonzero entry at row $\ilx(\widetilde Z^{j^\star})$.
That entry survives in \(x\) and realizes the maximum first-coordinate grade.
Similarly, the uniqueness of $\icx(\widetilde Z^j)$ gives the maximum second-coordinate grade.
Hence
\begin{equation*}
\deg_{\mathbb N^2}(x)
=
\bigvee_{\lambda_j\ne0}
\deg_{\mathbb N^2}\bigl(\widetilde Z[:,j]\bigr)
\end{equation*}
By Proposition~\ref{prop:coordinate-bounding}, this identity implies
the Graded Basis Correspondence condition. Part~2 of
Proposition~\ref{prop:correspondence} then shows that the columns
of \(\widetilde Z\) form a graded basis of \(\ker R\).
\end{proof}

\begin{algorithm}[H]
\SetAlgoLined
\caption{{\sc Kernel}($R$)}
\label{alg:kernel}
\KwIn{A graded matrix $R$ over $\field$}
\KwOut{The graded matrix $\bker(R)$.}
\BlankLine
Compute $(\widetilde R, V_{\widetilde R}) \leftarrow$ {\sc OneParamKer}($R_{\lex, \lex}, {\tt true}$)\;
%Compute $Z:=\bker(R_{\text{lex}, \text{lex}})$\;
Compute $Z \gets V_{\widetilde R} [:,\mathcal{Z}]$\tcp*{zero columns of $\widetilde{R}$}
Compute $\widetilde Z\leftarrow$ {\sc OneParamKer}($Z_{\colex,\lex}$, {\tt false})\;
\KwRet $\bker(R)\leftarrow \widetilde Z$\ with $\gr(j) = \deg_{\N^2}(\widetilde Z^j)$ for each column $j$;
\end{algorithm}

We denote the matrix returned by Algorithm~\ref{alg:kernel}
as $\bker(R)$.
The columns of $\bker(R)$ form a graded basis of $\ker R$.

\section{Presentation Algorithms}
\subsection{Computing a presentation}

Recall that the $p$-th homology module is defined as the quotient $H_p = \ker d_p / \im d_{p+1}$ where $d_p$ and $d_{p+1}$ are given by Eq.~\eqref{eq:chain-complex}. Our goal is to compute a free presentation matrix $[\Pi]$ so that the sequence
\begin{equation}\label{eq:presentation_seq}
  C_{p+1} \xrightarrow{\quad \Pi \quad} \ker d_p \xtwoheadrightarrow{\quad} H_p
\end{equation} 
is exact.
Let $K = \bker([d_p])$ be the matrix of a graded basis of $\ker d_p$, and let $D^j$ denote the $j$-th column of $[d_{p+1}]$.
Write $m_{\ker}$ and $m_d$ for the numbers of columns of $K$ and $[d_{p+1}]$, respectively. 
We assemble a block matrix $T$ over the field $\field$ with the concatenation:
\begin{equation}
    T = \begin{pmatrix} K & \vline & [d_{p+1}] \end{pmatrix}
\end{equation}
We keep the rows of $K$ and $[d_{p+1}]$ in the colexicographic order.
Let $\gr(j)$ denote the grade of the boundary column $D^j$.
Since $d_p d_{p+1}=0$, the column $D^j$ represents a cycle at grade $\gr(j)$.
By the graded basis property of $K$, $D^j$ can be expressed using only columns of $K$ whose grades are coordinatewise at most $\gr(j)$.
Since the rows are in colexicographic order, the columns of $K$ have distinct pivot rows.
We reduce each boundary column $D^j$ to zero using the columns of $K$ and record the coefficients in $x_j$, so that $D^j = K x_j$.
Since the columns of $K$ are linearly independent, $x_j$ is the unique coefficient vector for $D^j$.
Thus each nonzero entry of $x_j$ corresponds to a column of $K$ whose grade is at most $\gr(j)$. 
Keeping the columns of $[d_{p+1}]$ in their original order, we record the relation $D^j - K x_j = 0$ as
\begin{equation}
    V_{T} [:, j] = \begin{pmatrix} - x_j \\ \hline e_j \end{pmatrix},
\end{equation}
where $e_j\in \field^{m_d}$ has a $1$ in position $j$ and zeros elsewhere.
Since $x_j$ gives the coordinates of $D^j$ in the cycle basis, the presentation matrix is the negative of the top block of $V_{T}$:
\begin{equation}
    [\Pi]= - V_{T} [1:m_{\ker},:].
\end{equation}

\begin{algorithm}[H]
\SetAlgoLined
\caption{\textsc{HomPres}$([d_p],[d_{p+1}])$}
\label{alg:homology_presentation}
\KwIn{Matrices $[d_p]$ and $[d_{p+1}]$ over
$\field$, with their row and column grades.}
\KwOut{The sliced presentation matrix $[\Pi]$ for $H_p$.}
\BlankLine

Compute $K \leftarrow$ \textsc{Kernel}$([d_p])$\;
Let $m_{\ker}$ and $m_d$ be the numbers of columns of $K$ and
$[d_{p+1}]$, respectively\;
Form the block matrix
$T = \begin{pmatrix} K & \vline & [d_{p+1}] \end{pmatrix}$
\tcp*{common colex row order}

$(\widetilde T, V)\gets$ \textsc{OneParamKer}$(T,{\text{\tt true}})$\; 
$V_{T}\gets V[:,\,m_{\ker}+1:m_{\ker}+m_d]$\;

Extract $[\Pi]\leftarrow -V_T [1:m_{\ker},:]$\;
Assign $[\Pi]$ the column grades of $K$ and $[d_{p+1}]$ as row and column grades, respectively\;
\KwRet $[\Pi]$\;
\end{algorithm}

\subsection{Correctness and complexity analysis}

\begin{proposition}
\label{prop:prese-correctness}
The map $\Pi: C_{p+1} \to \ker d_p$ represented by the matrix $[\Pi]$ induces a free presentation of the homology module $H_p$, satisfying $H_p \cong \coker(\Pi)$.
\end{proposition}

\begin{proof}
Let $D^j$ be column $j$ of $[d_{p+1}]$.
The call to \textsc{OneParamKer} leaves $K$ fixed because its pivots are distinct.
Every column of $[d_{p+1}]$ lies in the span of $K$, so $T$ has the same rank as $K$.
The nonzero reduced columns have distinct pivots, and all columns of $K$ remain nonzero.
Thus every column of $[d_{p+1}]$ reduces to zero.
Only columns of $K$ are used for reducing the columns of $[d_{p+1}]$, so the tracked column $V_T [:,j]$ retains the bottom block $e_j$.
Since $\widetilde T = T V$, we have $T V_T [:,j]=0$.
In block form,
\begin{equation}
    \begin{pmatrix} K &\vline& [d_{p+1}] \end{pmatrix}
    \begin{pmatrix}
        V_T [1:m_{\ker}, j] \\\hline
        V_T [m_{\ker}+1:m_{\ker}+m_d,j]
    \end{pmatrix}
    = 0.
\end{equation}
Substituting $e_j$ for the bottom block gives
\begin{equation}
    K (-V_T [1:m_{\ker},j])=[d_{p+1}]e_j=D^j.
\end{equation}

Thus column $j$ of the sliced matrix $[\Pi]$ gives the coordinates of $D^j$ in the cycle basis $K$. Consequently, \(\Pi\) is the boundary map \(d_{p+1}\) with its codomain restricted to \(\ker d_p\). Since every nonzero entry of \(x_j\) corresponds to a column of \(K\) whose grade is coordinatewise at most \(\gr(j)\), the map \(\Pi\) is degree-preserving. Since \(\Pi\) and \(d_{p+1}\) send each input to the same boundary, $\im \Pi=\im d_{p+1}$. Therefore
\begin{equation}
    \coker(\Pi)
    ={\ker d_p}/{\im \Pi}
    ={\ker d_p}/{\im d_{p+1}}
    =H_p.
\end{equation}
Hence the sequence $C_{p+1}\xrightarrow{\Pi}\ker d_p\rightarrow H_p\to 0$ is exact. Both $C_{p+1}$ and $\ker d_p$ are free graded modules, so \(\Pi\) gives a free presentation of \(H_p\).
\end{proof}

{\bf Time and space complexity}:
The {\sc HomPres} routine takes $[d_p]$ and $[d_{p+1}]$ as input both of which have dimensions $O(n)\times O(n)$.
Assuming that $\omega>2$, the routine {\sc Kernel}($[d_p]$) takes $O(n^\omega)$ field operations because $[d_p]$ is of size $O(n) \times O(n)$.
The columns of $K:=\bker([d_p])$ are linearly independent, so $K$ has at most as many columns as rows.
Hence the block matrix \(T=(K\; \mid \; [d_{p+1}])\) has \(O(n)\) rows and \(O(n)\) columns.
The call to \textsc{OneParamKer}(T, {\tt true}) takes \(O(n^\omega)\) field operations.
Forming \(V_T\) and extracting \([\Pi]\) take \(O(n^2)\) time.
Therefore, {\sc HomPres} computes a presentation of an input chain complex given by two $O(n)\times O(n)$ matrices in $O(n^\omega)$ time.
The space complexity is $O(n^2)$, including the matrices and the temporary storage used by Morozov--Skraba reductions~\cite{MorozS25}.

\subsection{Computing minimal presentation}

We now minimize the presentation matrix representing the persistence module $M = \coker \Pi$, defined by the free presentation:
\begin{equation}
F_1 \xrightarrow{\Pi} F_0 \to M \to 0
\end{equation}
Let $[\Pi] \in \field^{|I| \times |J|}$ be a presentation matrix representing this degree-preserving morphism of finitely generated free $\mathbb{N}^2$-graded persistence modules.
The row index set $I$ marks the generators of $F_0$ with grades $\{\gr(i)\}_{i \in I}$, while the column index set $J$ marks the relations with grades $\{\gr(j)\}_{j \in J}$.
The minimization relies on the following property of the pivots of a graded kernel basis.

\begin{theorem}[Pivot pairs]
\label{thm:pivot-pairs}
Let $R\in\field^{|I|\times|J|}$ represent a degree-preserving morphism
$f\colon F\to G$ of finitely generated free $\mathbb N^2$-graded modules, and
let $\{z^{(\ell)}\}_{\ell\in L}$ be a basis of $\ker R$ whose values
$\ilx(z^{(\ell)})$ are pairwise distinct and whose values $\icx(z^{(\ell)})$ are
pairwise distinct.
The lexicographic and colexicographic orders use the same tie-breaking rule for column indices of equal grade.
Set
\[
P(R)=\{(\ilx(z^{(\ell)}),\icx(z^{(\ell)}))\mid \ell\in L\},
\qquad
J_{\mathrm{redundant}}=\{j\in J\mid (j,j)\in P(R)\}.
\]
\begin{enumerate}
    \item[(i)] $P(R)$ is the same for every such basis $\{z^{(\ell)}\}_{\ell \in L}$.
    \item[(ii)] The columns $R^j$, $j\in J\setminus J_{\mathrm{redundant}}$, form a
    minimal homogeneous generating set of $\im f$.
\end{enumerate}
\end{theorem}

\begin{proof}
By the proof of Theorem~\ref{thm:tilde-z-is-a-graded-basis-of-kerR}, which uses only the distinctness of the values $\ilx$ and of the values $\icx$, the vectors $z^{(\ell)}$ form a graded basis of $\ker R$, and in every nonzero combination of $z^{(\ell)}$ the entries at the largest participating value of $\ilx$ and at the
largest participating value of $\icx$ survive. For $0\neq z\in\field^{|J|}$, the
index $\ilx(z)$ realizes the largest first grade coordinate on the support of
$z$, and $\icx(z)$ the largest second one, so
\begin{equation}\label{eq:deg-pivots}
\deg_{\mathbb N^2}(z)=\gr(\ilx(z))\vee\gr(\icx(z)).
\end{equation}

\smallskip
\noindent($\ast$) Let $g=\deg_{\mathbb N^2}(z^{(\ell)})$.
Then $z^{(\ell)}$ has a nonzero entry in a row $j$ (corresponding to column $j$ of $R$) of grade $g$ if and only if
$\ilx(z^{(\ell)})=\icx(z^{(\ell)})$.
If $\ilx(z^{(\ell)})=\icx(z^{(\ell)})=j$, then $\gr(j)=g$
by~\eqref{eq:deg-pivots}. Conversely, suppose that $z^{(\ell)}_j\ne 0$ for some $j$ of grade $g$,
and let $S=\{j\in J\mid z^{(\ell)}_j\ne 0,\ \gr(j)=g\}$.
For every $i\notin S$ with $z^{(\ell)}_i\ne 0$, the grade $\gr(i)$ is coordinatewise at most $g$, with at least one coordinate strictly smaller. Thus $i$ precedes every index in $S$ in both orders. Since all indices in $S$ have grade $g$, the lexicographic and colexicographic orders agree on $S$ by the common tie-breaking rule. Thus both pivots are the last index of $S$ in this common order. Hence $\ilx(z^{(\ell)})=\icx(z^{(\ell)})$.

\smallskip
\noindent(i) For $a,b\in J$, let $K_{a,b}\subseteq\ker R$ consist of the vectors
supported on $\{j\mid j\preceq_\lex a,\ j\preceq_\colex b\}$.
Since the largest participating lexicographic and colexicographic pivots both survive in every nonzero linear combination, the vectors $z^{(\ell)}$ with $\ilx(z^{(\ell)})\preceq_{\lex}a$ and
$\icx(z^{(\ell)})\preceq_{\colex}b$ form a basis of $K_{a,b}$.
% By definition, the $z^{(\ell)}$ with $\ilx(z^{(\ell)})\preceq_\lex a$ and
% $\icx(z^{(\ell)})\preceq_\colex b$ form a basis of $K_{a,b}$. 
Hence the number of basis vectors with pivot pair $(a,b)$ is
$\dim K_{a,b} - \dim K_{a^-,b} - \dim K_{a,b^-} + \dim K_{a^-,b^-}$, where $a^-$ and
$b^-$ are the predecessors of $a$ and $b$ in the respective orders (Terms involving a nonexistent predecessor are taken as zero). This depends only on $R$ and the two fixed orders.

\smallskip
\noindent(ii) Let $j\in J_{\mathrm{redundant}}$ with
$\ilx(z^{(\ell)})=\icx(z^{(\ell)})=j$. The equation $Rz^{(\ell)}=0$ with
$z^{(\ell)}_j\neq0$ expresses $R^j$ through columns $R^k$ with
$k\prec_\colex j$ and $\gr(k)\le\gr(j)$. By induction in colexicographic order, every deleted column is generated by retained columns available at its grade. Hence the retained columns generate $\im f$.\\
\emph{Minimality.} Fix $g\in\mathbb N^2$ and let $J_g=\{j\in J\mid\gr(j)=g\}$. Let $V_g$ (resp.\ $V_{<g}$) be the span of the columns $R^j$ with $\gr(j)\le g$ (resp.\ $\gr(j)\le g$ and $\gr(j)\neq g$).
Since $G$ is free, $(\im f/(\mathfrak m \im f))_g\cong V_g/V_{<g}$\footnote{For a module $Q$, $(Q/\mathfrak{m}Q)_g$ is isomorphic to a subspace of $Q_g$ spanned by the generators 
born at grade $g$ in a chosen minimal homogeneous generating set of $Q$.}, where $\mathfrak m=\langle t_1,t_2 \rangle$ is the maximal ideal of $\field[t_1,t_2]$. Now we show that the retained columns of grade $g$ give a basis of this quotient. Consider the surjective map
\[
\psi_g\colon \field^{|J_g|}\longrightarrow V_g/V_{<g},
\qquad
(a_j)_{j\in J_g}\longmapsto
\left[\sum_{j\in J_g} a_j R^j\right].
\]
A vector $a=(a_j)_{j\in J_g}$ lies in $\ker\psi_g$ precisely when
$\sum_{j\in J_g}a_jR^j$ lies in $V_{<g}$. Thus the kernel is the image of the coordinate restriction $\rho_g\colon(\ker R)_g\to\field^{|J_g|}$, given by $\rho_g(x)=(x_j)_{j\in J_g}$. So, $\rk \rho_g
=\dim(\ker\psi_g).$
Applying the rank--nullity theorem to the surjective map $\psi_g$ gives:
\[
\dim(V_g/V_{<g})=|J_g|-\dim\ker\psi_g
=|J_g|-\rk \rho_g.
\]
The vectors $z^{(\ell)}$ of degree at most $g$ form a basis of
$(\ker R)_g$. By $(*)$, precisely those $z^{(\ell)}$ of degree $g$ with
$\ilx(z^{(\ell)})=\icx(z^{(\ell)})$ have nonzero restrictions
to $J_g$. Each such restriction retains its colex pivot.
These pivots are pairwise distinct, so the nonzero restrictions
are linearly independent. Hence $\rk \rho_g
=|J_g\cap J_{\mathrm{redundant}}|.$\\
The retained columns of grade $g$ therefore span $V_g/V_{<g}$
and their number is exactly its dimension. Their classes form a
basis at every grade $g$, so the Graded
Nakayama lemma (Appendix~\ref{sec:minimality}) proves the minimality.
\end{proof}

\begin{figure}[htbp]
\centering
\resizebox{\linewidth}{!}{%
\begin{tikzpicture}[
  font=\footnotesize,
  face/.style={align=center},
  lexb/.style={draw,thick,rectangle,minimum size=8pt,inner sep=0pt},
  colexb/.style={draw,thick,circle,minimum size=12pt,inner sep=0pt},
  pics/gradeaxes/.style={code={
    \fill[blue!7] (0,0) rectangle (1.4,1.4);
    \draw[gray!55,dashed] (1.4,0) -- (1.4,1.4) -- (0,1.4);
    \draw[-{Stealth[length=4pt]}] (0,0) -- (2.35,0) node[right] {$t_1$};
    \draw[-{Stealth[length=4pt]}] (0,0) -- (0,2.1) node[above] {$t_2$};
    \fill (0,0) circle (1.3pt) node[below left] {$\tau_1,\tau_2$};
    \fill (1.4,0) circle (1.3pt) node[below=3pt] {$\tau_3$};
  }}
]

% (a) The four triangular faces, unfolded
\coordinate (A) at (0,0);
\coordinate (B) at (2,0);
\coordinate (C) at (1,1.732);
\coordinate (D) at (1,-1.732);
\coordinate (E) at (-1,1.732);
\coordinate (F) at (3,1.732);

\filldraw[fill=gray!15]   (A) -- (B) -- (C) -- cycle;
\filldraw[fill=gray!15]   (A) -- (B) -- (D) -- cycle;
\filldraw[fill=blue!15]   (A) -- (C) -- (E) -- cycle;
\filldraw[fill=orange!20] (B) -- (C) -- (F) -- cycle;

\node[face] at (1,0.58)  {$\tau_1$\\$(0,0)$};
\node[face] at (1,-0.58) {$\tau_2$\\$(0,0)$};
\node[face] at (0,1.15)  {$\tau_3$\\$(1,0)$};
\node[face] at (2,1.15)  {$\tau_4$\\$(0,1)$};

\foreach \pt/\id/\pos in {
  A/1/below left,B/2/below right,C/3/above,
  D/4/below,E/4/above left,F/4/above right}{
  \fill (\pt) circle (1pt) node[\pos,font=\scriptsize] {$\id$};
}
\node at (1,-2.45) {(a) Face grades};

% (b) The lex and colex pivots are different
\begin{scope}[shift={(4.5,-0.65)}]
  \pic {gradeaxes};
  \fill (0,1.4) circle (1.3pt) node[left=3pt] {$\tau_4$};
  \node[lexb] at (1.4,0) {};
  \node[colexb] at (0,1.4) {};
  \node[draw,diamond,fill=white,inner sep=1.4pt] at (1.4,1.4) {};
  \node[above right] at (1.4,1.4) {$(1,1)$};
  \node[align=center] at (1,-1.8)
    {(b) $\ilx(z)=\tau_3$, $\icx(z)=\tau_4$\\$\beta_2(1,1)=1$};
\end{scope}

% (c) Move tau_4 to grade (1,1)
\begin{scope}[shift={(8.8,-0.65)}]
  \pic {gradeaxes};
  \fill (1.4,1.4) circle (1.3pt) node[above right=3pt] {$\tau_4$};
  \node[lexb] at (1.4,1.4) {};
  \node[colexb] at (1.4,1.4) {};
  \node[align=center] at (1,-1.8)
    {(c) $\ilx(z)=\icx(z)=\tau_4$\\Relation $\tau_4$ is redundant};
\end{scope}

\end{tikzpicture}%
}
\caption{Moving $\tau_4$ from grade $(0,1)$ to $(1,1)$ makes its relation redundant.}
\label{fig:tetra}
\end{figure}
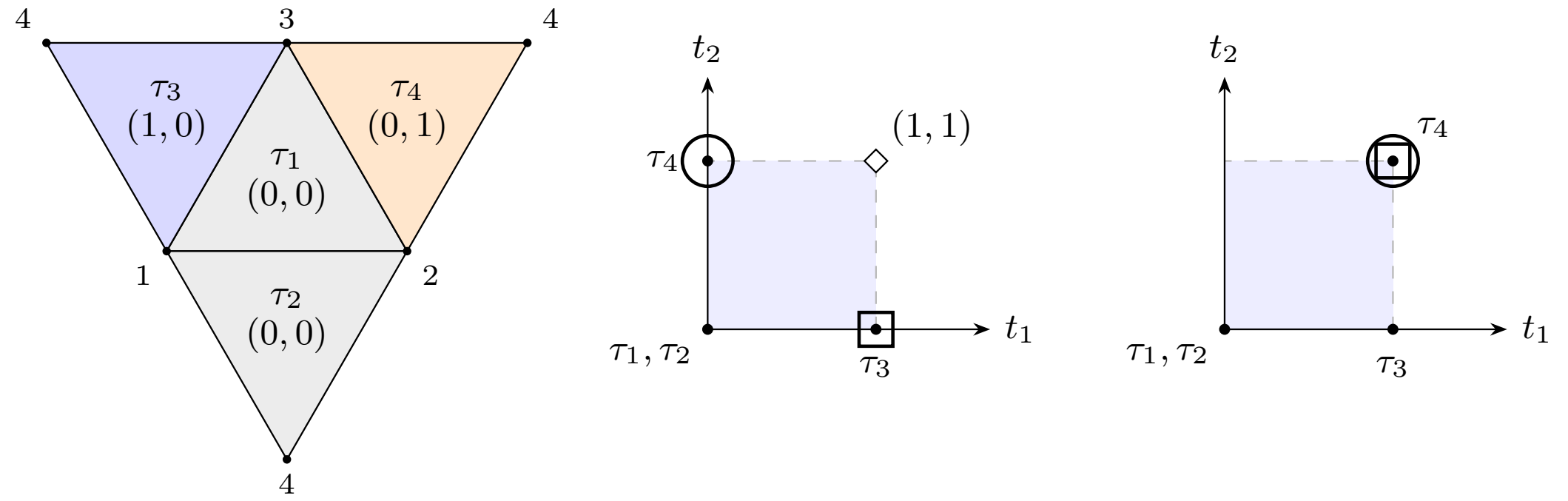

Figure~\ref{fig:tetra} illustrates Theorem~\ref{thm:pivot-pairs}
on the boundary of a tetrahedron over $\mathbb F_2$. All vertices and
edges have grade $(0,0)$, and $z=\tau_1+\tau_2+\tau_3+\tau_4$ generates $\ker d_2$.

\begin{remark}
Part~(i) is analogous to the one-parameter Pairing Lemma~\cite{edelsbrunner2010computational}, where the ranks of the lower-left submatrices of the boundary matrix determine the persistence pairs.
\end{remark}

We minimize this presentation matrix via two consecutive steps without altering its cokernel module:

\begin{itemize}
  \item \textbf{Step (i) — Deletion of redundant relations:} 
  For each column $v$ of $\bker([\Pi])$, mark $j$ for deletion if $\ilx(v)=\icx(v)=j$. The marked indices are exactly those in
  $J_{\mathrm{redundant}}$ from Theorem~\ref{thm:pivot-pairs}.
  Since $v_j\ne 0$, the equation $[\Pi]v=0$ expresses column $j$
  as a linear combination of other columns of grade at most $\gr(j)$.
  By Theorem~\ref{thm:pivot-pairs}(ii), we can delete all marked
  columns at once. The remaining columns form a minimal homogeneous
  generating set of $\im \Pi$.
  
  \item \textbf{Step (ii) — Deletion of trivial column-row pairs:} 
  Order the remaining rows and columns lexicographically by grade.
  Process the columns in this order. For each column $j$, let $i$
  be its last nonzero row in the current matrix. If $\gr(i)=\gr(j)$,
  use column $j$ to clear row $i$ in all later columns by graded
  column operations. Then delete row $i$ and column $j$.
  This cancellation preserves the graded cokernel.
  Removed columns are denoted as $J_\mathrm{trivial}$.
\end{itemize}

\begin{algorithm}[H]
\SetAlgoLined
\caption{{\sc MinPres}($[\Pi]$)}
\label{alg:presentation_minimization}
\KwIn{A graded presentation matrix $[\Pi]\in \field^{|I|\times|J|}$.}
\KwOut{A minimal graded presentation matrix $[\Pi]_{\min}$.}
\BlankLine

Compute $\bker([\Pi]) \in \field^{|J|\times|L|} \leftarrow\textsc{Kernel}([\Pi])$\;
Set $J_{\mathrm{redundant}}\leftarrow\varnothing$\;
\ForEach{column $x$ of $\bker([\Pi])$}{
  \If{$\ilx(x)=\icx(x)$}{
    Add $\ilx(x)$ to $J_{\mathrm{redundant}}$\;
  }
}
Set $J'\leftarrow J\setminus J_{\mathrm{redundant}}$ and
$[\Pi]\leftarrow[\Pi][:,J']$\;

Order the rows and columns of $[\Pi]$ lexicographically by grade\;

\ForEach{$j\in J'$ in its existing column order}{
  Let $\rho_j$ be the index of the last nonzero row of column $j$
  in the current matrix $[\Pi]$\;
  \If{$\gr(\rho_j)=\gr(j)$}{
    \ForEach{$k > j$ with
      $[\Pi][\rho_j,k]\ne 0$}{
      Add $-\dfrac{[\Pi][\rho_j,k]}{[\Pi][\rho_j,j]}
      [\Pi][:,j]$ to $[\Pi][:,k]$\;
    }
    delete row $\rho_j$ and column $j$ from $[\Pi]$\;
  }
}
\KwRet{$[\Pi]$ as $[\Pi]_{\min}$}\;
\end{algorithm}

The column additions in Step~(ii) of Algorithm~\ref{alg:presentation_minimization}
take cubic time in the worst case.
To obtain the $O(n^\omega)$ bound,
we implement Step~(ii) in
Proposition~\ref{proposition:minpres-in-matrix-mult} of the appendix.

\begin{theorem}[Correctness of Presentation Minimization]
\label{thm:minpres-correctness}
Let $M = \coker \Pi$ be the $\mathbb{N}^2$-graded persistence module presented by $[\Pi] \in \field^{|I| \times |J|}$.
Let $\Pi_{\min}$ be the graded map represented by the matrix returned
by Algorithm~\ref{alg:presentation_minimization}.
We have $\coker \Pi_{\min} \cong M$ as $\mathbb{N}^2$-graded persistence modules, and $\Pi_{\min}$ is a minimal presentation.
\end{theorem}

\begin{proof}
First, we show that each step of the algorithm preserves the isomorphism class of the graded cokernel module and hence $\Pi_{\min}$ is a presentation of $M$. Then, we show that indeed $\Pi_{\min}$ is a minimal presentation.

\medskip
\noindent\textbf{Correctness of Redundant Relation Elimination (Step i):}
A column $x$ of $\bker([\Pi])$ is flagged if and only if $\ilx(x)=\icx(x)$.
Hence Step~(i) deletes exactly $J_{\mathrm{redundant}}$. By
Theorem~\ref{thm:pivot-pairs}(ii), the retained columns form a minimal
homogeneous generating set of $\im\Pi$. Consequently
$\coker\Pi=F_0/\im(\Pi)=F_0/\im([\Pi][:,J'])$, and no retained column is
redundant.

\medskip
\noindent\textbf{Correctness of Trivial Pair Elimination (Step ii):}

Let $J_{\mathrm{trivial}}\subseteq J'$ be the set of column indices deleted by Algorithm~\ref{alg:presentation_minimization}.
For each $j\in J_{\mathrm{trivial}}$, let $i=\rho_j$ be its pivot row in the current matrix, and let $g=\gr(i)=\gr(j)$.
Rescale column $j$ so that its pivot entry is $1$. At grade $g$, column $j$ then represents $e_i+w$, where $w$ is a combination of the other generators viewed at grade $g$. In the cokernel, this gives $[e_i]=-[w].$
If another column $k$ has a nonzero entry in row $i$, then
$\gr(j)=\gr(i)\le\gr(k)$.
Thus column $j$ can be used at grade $\gr(k)$ to clear that entry by an invertible graded column operation.
Any earlier retained column with a nonzero entry in row $i$
would have the same grade as column $j$, by gradedness and
the lexicographic column order, and would therefore already
have been cancelled. Thus row $i$ is already zero in all
earlier retained columns, so clearing only to the right suffices.
After clearing row $i$, every other column uses only the remaining generators.
Replacing $e_i$ by $e_i'=e_i+w$ is a graded change of basis that
makes column $j$ map its source generator to $e_i'$.

At any grade $g'$ with $g\le g'$, the summands generated by column $j$ and by $e_i'$ give an identity map $\field\to \field$. At grades where
$g\not\le g'$, both summands are zero. This graded summand has zero
cokernel. If $\Pi'$ is the map obtained by deleting row $i$ and
column $j$ after clearing, then
\begin{equation}
    \coker\Pi'\cong\coker\Pi
\end{equation}
as graded persistence modules. Applying this argument to every
$j\in J_{\mathrm{trivial}}$ gives $\coker\Pi_{\min}\cong M$.

If a column is not removed, then $\gr(\rho_j) \neq \gr(j)$, so it has no same-grade nonzero entries.
Hence, this column is not part of a trivial pair.
Therefore, no trivial pairs remain.

Using the graded Nakayama Lemma, $\Pi_{\min}$ is shown to be a minimal presentation (see Appendix~\ref{sec:minimality}).
Intuitively, for each grade \(g\), the remaining generators of grade \(g\) form a basis of \(M_g\) modulo the images from strictly lower grades, because the final matrix has no nonzero equal-grade entries. Likewise, the remaining relation columns of grade \(g\) form a basis of \((\im \Pi_{\min})_g\) modulo the images from strictly lower grades, because no redundant columns remain. Thus \([\Pi]_{\min}\) is a minimal graded presentation.
\end{proof}

\section{Computing a minimal resolution and graded Betti numbers}
\label{subsec:resolution-and-beti-numbers}

The presentation matrix minimization algorithm (Algorithm \ref{alg:presentation_minimization}) can be naturally extended to construct the complete, minimal free resolution of the graded homology module $H_p$.
As we indicated in Section~\ref{sec:homology-presentation-in-2-param}, the minimal free resolution of any finitely generated $\mathbb{N}^2$-graded module has length at most $2$, meaning we do not need to compute any step beyond the second syzygy.
The complete minimal free resolution of $H_p$ has the following form:
\begin{equation}
    0 \to F_2 \xrightarrow{\Pi_2} F_1 \xrightarrow{\Pi_{\min}} F_0 \to H_p \to 0
\end{equation}
where $\Pi_2$ can be computed by computing a graded basis of $\ker \Pi_{\min}$.
However, we can avoid this extra kernel computation by observing
that the second syzygy map $\Pi_2$ can be extracted directly from $\bker([\Pi])$, shown in the following theorem.

\begin{figure}[htbp]
\centering
\begin{tikzpicture}[
  x=1cm,y=1cm,font=\footnotesize,
  groupbrace/.style={decorate,decoration={brace,amplitude=4pt}}
]

% Matrix blocks
\fill[gray!15] (1.6,1.7) rectangle (5,2.6);
\fill[blue!15] (1.6,0) rectangle (5,1.7);
\draw (0,0) rectangle (5,4.1);
\draw (1.6,0) -- (1.6,4.1);
\draw (0,1.7) -- (5,1.7);
\draw (0,2.6) -- (5,2.6);

% Nonzero entries in the diagonal block
\foreach \x/\y in {0.2/3.9,0.5/3.62,0.8/3.34,1.1/3.06,1.4/2.78}
  \fill (\x,\y) circle (1.4pt);

\node at (3.3,3.35) {$0$};
\node at (0.8,2.15) {$\ast$};
\node at (0.8,0.85) {$\ast$};
\node at (3.3,2.15) {Deleted in Step~(ii)};
\node at (3.3,0.85) {\normalsize $[\Pi_2]$};

% Column groups
\draw[groupbrace] (0,4.22) -- (1.6,4.22)
  node[midway,above=6pt] {$\ilx=\icx$};
\draw[groupbrace] (1.6,4.22) -- (5,4.22)
  node[midway,above=6pt] {$L_{\min}$ ($\ilx\ne\icx$)};

% Row groups
\draw[groupbrace] (-0.12,2.6) -- (-0.12,4.1)
  node[midway,left=6pt] {$J_{\mathrm{redundant}}$};
\draw[groupbrace] (-0.12,1.7) -- (-0.12,2.6)
  node[midway,left=6pt] {$J_{\mathrm{trivial}}$};
\draw[groupbrace] (-0.12,0) -- (-0.12,1.7)
  node[midway,left=6pt] {$J_{\min}$};

\node[below] at (2.5,-0.10) {$K=\bker([\Pi])$};
\end{tikzpicture}
\caption{The blue block is the second differential $[\Pi_2]=K[J_{\min},L_{\min}]$.}
\label{fig:slicing}
\end{figure}
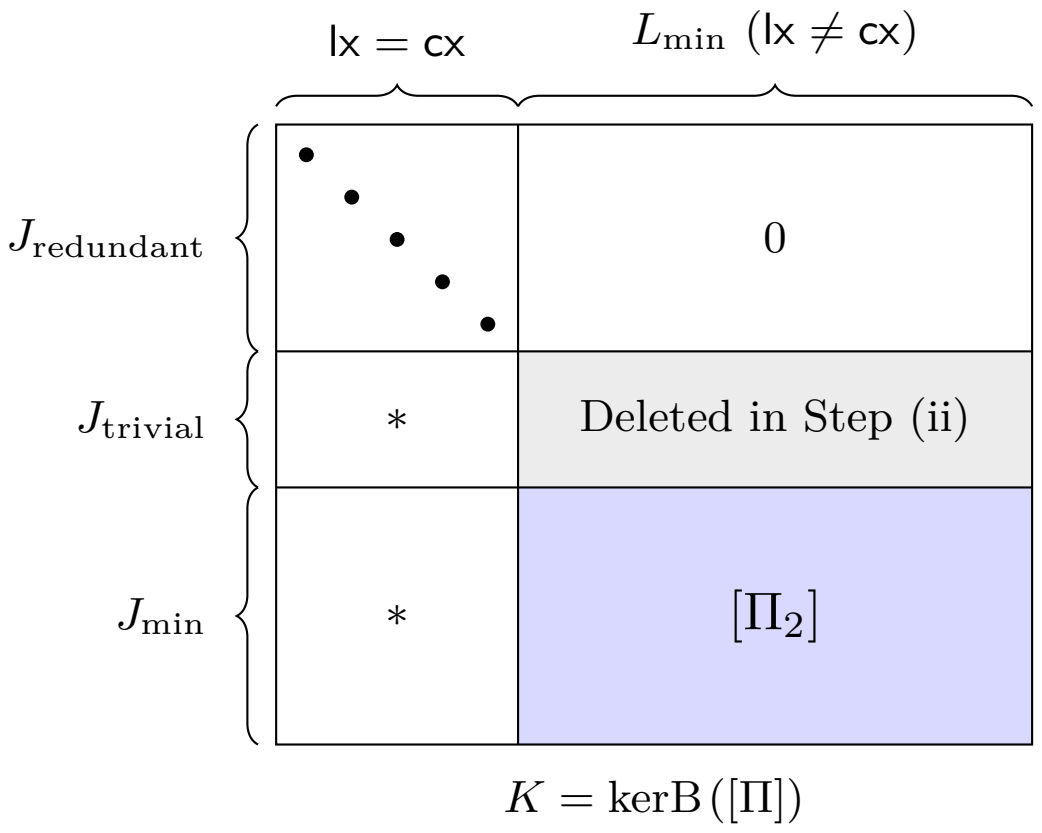

\begin{theorem}[Extracting a minimal resolution]
\label{thm:resolution-extraction}
    Let $K=\bker([\Pi])\in\field^{|J|\times|L|}$ be the matrix
    computed by $\textsc{Kernel}([\Pi])$ in
    Algorithm~\ref{alg:presentation_minimization}.
    Let $I_{\min}$ and $J_{\min}$ index the surviving presentation
    rows and columns, and set $L_{\min} =\{\ell\in L: \ilx(K^\ell)\neq\icx(K^\ell)\}$.
    Then
    \begin{equation}
        [\Pi_2]=K[J_{\min},L_{\min}] \quad (\text{See Figure~\ref{fig:slicing}})
    \label{eq:Pi2}
    \end{equation}
    completes $[\Pi]_{\min}$ to the minimal free resolution above, where $F_0,F_1,F_2$ have homogeneous bases indexed by   $I_{\min},J_{\min},L_{\min}$, respectively, with their inherited grades.
\end{theorem}

\begin{proof}
For each $j\in J_{\mathrm{redundant}}$, the corresponding column $\ell\in L\setminus L_{\min}$ of $\bker([\Pi])$ has pivot $j$ in the colex order and grade $\gr(j)$. With the same tie-breaking in lex and colex orderings, its pivot in the lex order is also $j$. After the first reduction of $[\Pi]_{\lex,\lex}$ in \(\textsc{Kernel}([\Pi])\), only the kernel vector associated with $j$ has a nonzero entry in row $j$, because zero columns are not added to others.
This property holds for both the lazy and exhaustive
reductions of~\cite[Section~2, Lemma~2]{MorozS25}.
The second reduction applied to the kernel-basis matrix with colex-ordered rows preserves these zeros. Once the vector with pivot $j$ has been processed, its use on a later vector requires a nonzero entry in row $j$, and all other  vectors have zero in that row. Thus a kernel vector supported on $J'=J\setminus J_{\mathrm{redundant}}$ is a combination of only the basis columns indexed by $L_{\min}$.
Keeping only rows indexed by $J'$ gives a graded basis of the
kernel after redundant-relation deletion.

For each \(j\in J_{\mathrm{trivial}}\), the algorithm uses column \(j\) to clear its pivot row in every other remaining presentation column. When a kernel vector is expressed in the updated relation module basis, its \(j\)-th coordinate becomes zero because column \(j\) is now the only column with a nonzero entry in the pivot row.
This change of coordinates leaves every coordinate other than \(j\) unchanged.
Deleting coordinate \(j\) therefore gives a graded isomorphism to the kernel of the shortened presentation. In the kernel basis matrix, we simply delete row \(j\) and keep all its columns.

Applying this to each trivial pair, and using the restriction already justified for redundant-column deletion, gives $[\Pi_2]$ in Eq.~\eqref{eq:Pi2}. Since $\Pi_2$ maps $F_2$ isomorphically onto $\ker\Pi_{\min}$, and
$\ker\Pi_{\min}\subseteq\mathfrak m F_1$ (Appendix~\ref{sec:minimality}),
every entry of the matrix of $\Pi_2$ over $A$ lies in $\mathfrak m$. Hence the resolution is minimal.
\end{proof}

Once the minimized matrices $[\Pi]_{\min}$ and $[\Pi_2]$ have been extracted, the graded Betti numbers can be read off from them.
By definition, the $k$-th graded Betti number $\beta_k(g)$ counts the number of minimal generators of the $k$-th syzygy module born at grade $g \in \mathbb{N}^2$.
Because Algorithm \ref{alg:presentation_minimization} and the subsequent row projection step remove all redundant elements and trivial pairs, the resulting resolution is minimal.
Consequently, the graded Betti numbers are obtained directly by counting the remaining indices at each grade:

\begin{itemize}
    \item \textbf{Zeroth Betti Numbers ($\beta_0$):} The number of minimal generators of $H_p$ at grade $g$, given by the row grades of $[\Pi]_{\min}$:
    $\beta_0(g) = |\{ i \in I_{\min} \mid \gr(i) = g \}|$
    \item \textbf{First Betti Numbers ($\beta_1$):} The number of minimal relations of $H_p$ at grade $g$, given by the column grades of $[\Pi]_{\min}$:
   $ \beta_1(g) = |\{ j \in J_{\min} \mid \gr(j) = g \}|$
    \item \textbf{Second Betti Numbers ($\beta_2$):} The number of minimal higher-order relations at grade $g$, given by the column grades of $[\Pi_2]$:  
    $\beta_2(g) = \bigl|\{\ell \in L_{\min} \mid \gr(\ell) = g\}\bigr|.$
\end{itemize}

By Hilbert's Syzygy Theorem for 2-parameter persistence, all higher Betti numbers $\beta_k$ for $k \ge 3$ vanish identically. Thus, the trio $(\beta_0, \beta_1, \beta_2)$, called the Betti table, determines the
graded isomorphism types of the free modules appearing
in the minimal resolution of $H_p$.

\begin{theorem}
\label{thm:presentation-and-resolution-in-matmul-time}
Given two $O(n)\times O(n)$ boundary matrices representing an input free chain complex indexed by $\N^2$, a minimal presentation, a minimal resolution, and the Betti table for the homology module induced by the chain complex
can be computed in $O(n^\omega)$ time where $2<\omega<2.373$.
\end{theorem}

\begin{proof}
We have already argued that computation of $\Pi$ takes $O(n^\omega)$ time. The algorithm for computing $\Pi_{\min}$ calls the {\sc Kernel} routine on $[\Pi]$, which has dimensions $O(n)\times O(n)$. Therefore, computation
of $\bker([\Pi])$ takes $O(n^\omega)$ time.
Elimination of redundant columns $J_{\mathrm{redundant}}$ from $[\Pi]$ is
a single scan of the pivot pairs (Theorem~\ref{thm:pivot-pairs}) followed by column deletions, which takes $O(n^2)$ time.
Eliminating the trivial column-row pairs can be achieved
in $O(n^\omega)$ time using the construction of Appendix~\ref{app:minpres-in-matmult}.
Therefore, in total, computing $\Pi_{\min}$ from the input chain complex takes $O(n^\omega)$ time. Furthermore, we have already argued that the matrix $[\Pi_2]$ 
can be obtained during the computation
of $\Pi_{\min}$ in $O(n^2)$ additional time.
Obtaining the Betti table takes $O(n)$ additional time for counting grades.
The claim follows.
\end{proof}

\begin{proposition}[Rigidity]
\label{prop:presentation-rigidity}

Let $\Pi\colon F_1\to F_0$ be a minimal presentation of a finitely
generated bigraded $\field[t_1,t_2]$-module $M$. Suppose that the
basis grades of $F_0$ are pairwise incomparable, and that the basis
grades of $F_1$ are pairwise incomparable. For any other minimal presentation $\Pi'$ of $M$, the matrices
$[\Pi']$ and $[\Pi]$ have the same row grades and the same column
grades. After matching rows and columns by grade, $[\Pi']$ is
obtained from $[\Pi]$ by rescaling rows and columns by nonzero
elements of $\field$. In particular, if $\field=\mathbb F_2$, its matrix
equals $[\Pi]$.
\end{proposition}

\begin{proof}
Let $\Pi'\colon F'_1\to F'_0$ be another minimal presentation of $M$.
By uniqueness of minimal graded presentations up to graded
isomorphism, there are graded isomorphisms
$\phi_0\colon F_0\to F'_0$ and $\phi_1\colon F_1\to F'_1$ such that
\[
\Pi'\phi_1=\phi_0\Pi.
\]
In particular, $F_i$ and $F'_i$ have the same basis grades for
$i=0,1$. A graded map sends a basis element of grade $g$ to a
combination of basis elements of grades at most $g$. Since the basis
grades in each module are pairwise incomparable, the only available
basis element is the one of grade $g$. Thus each $\phi_i$ sends a
basis element to a nonzero scalar multiple of the basis element of
the same grade. After matching the bases by grade, let $D_i$ be the invertible diagonal matrix representing $\phi_i$ for $i=0,1$. Then $\Pi'\phi_1=\phi_0\Pi$ gives $[\Pi']=D_0[\Pi]D_1^{-1}$. Thus $[\Pi']$ is obtained from $[\Pi]$ by rescaling its rows and columns. If $\field=\mathbb F_2$, both diagonal matrices are the identity, so $[\Pi']=[\Pi]$.
\end{proof}

\begin{theorem}[Hardness]
\label{thm:optimality}
Suppose that a minimal presentation matrix of $H_p$ can be
computed in time $T(n)$ for a free $\mathbb N^2$-graded chain complex
\[
C_{p+1}\xrightarrow{d_{p+1}} C_p\xrightarrow{d_p} C_{p-1}
\]
over $\field[t_1,t_2]$, where each chain module has rank at most $n$.
Then two $n\times n$ matrices over $\field$ can be multiplied in
time $T(2n+1)+O(n^2)$. In particular, for every $c\geq 2$, an
$O(n^c)$-time algorithm for computing a minimal presentation yields
an $O(n^c)$-time algorithm for matrix multiplication over $\field$.
\end{theorem}
\begin{figure}[t]
\centering
\begin{tikzpicture}[font=\footnotesize,
  rowpt/.style={circle,draw,fill=white,inner sep=1.3pt},
  colpt/.style={rectangle,draw,fill=black,inner sep=1.6pt},
  anchorrow/.style={circle,draw,fill=gray!55,inner sep=1.3pt},
  anchorcol/.style={rectangle,draw,fill=gray!55,inner sep=1.6pt},
  midpt/.style={diamond,draw,fill=white,inner sep=1.4pt},
  arr/.style={-{Stealth[length=4pt]},thick},
  sm/.style={font=\scriptsize}]
% ---------------- (a) grades, n = 4
\begin{scope}[x=0.38cm,y=0.38cm]
  \fill[blue!7] (0,0) rectangle (4,4);
  \fill[orange!12] (4,4) rectangle (9,9);
  \draw[gray!35,very thin,step=1] (0,0) grid (9,9);
  \draw[-{Stealth[length=4pt]}] (0,0) -- (9.7,0) node[right] {$t_1$};
  \draw[-{Stealth[length=4pt]}] (0,0) -- (0,9.7) node[above] {$t_2$};
  \draw[dashed,gray] (0,4) -- (4,0);
  \draw[dashed,gray] (4,8) -- (8,4);
  \foreach \k in {1,...,4} \node[rowpt] (v\k) at (\k,4-\k) {};
  \foreach \l in {1,...,4} \node[colpt] (d\l) at (4+\l,8-\l) {};
  \node[anchorrow] (vs) at (0,4) {};
  \node[anchorcol] (ds) at (4,8) {};
  \node[midpt] (m) at (4,4) {};
  \node[right=1pt] at (vs) {$v_*$};
  \node[above right=-2pt] at (v1) {$v_1$};
  \node[below=1pt] at (v4) {$v_n$};
  \node[left=1pt] at (ds) {$\delta_*$};
  \node[above right=-2pt] at (d1) {$\delta_1$};
  \node[right=1pt] at (d4) {$\delta_n$};
  \node[right=2pt,fill=white,inner sep=1pt] at (m) {$u_j,\iota_j$};
  \node at (4.6,-2.3) {(a) grades};
\end{scope}
% ---------------- (b) the matrices: blocks of size n (0.85) and 1 (0.32)
\begin{scope}[xshift=4.5cm,yshift=1.0cm]
  % ---- [d_{p+1}]
  \draw (0,0) rectangle (2.02,2.02);
  \draw (0.85,0) -- (0.85,2.02); \draw (1.7,0) -- (1.7,2.02);
  \draw (0,1.17) -- (2.02,1.17); \draw (0,0.32) -- (2.02,0.32);
  \node at (0.425,1.595) {$I_n$}; \node at (1.275,1.595) {$D$}; \node[sm] at (1.86,1.595) {$0$};
  \node at (0.425,0.745) {$E$}; \node at (1.275,0.745) {$0$}; \node[sm] at (1.86,0.745) {$\mathbf 1$};
  \node[sm] at (0.425,0.16) {$0$}; \node[sm] at (1.275,0.16) {$\mathbf 1^{\!\top}$}; \node[sm] at (1.86,0.16) {$1$};
  \node[left] at (0,1.595) {$u$}; \node[left] at (0,0.745) {$v$}; \node[left,sm] at (0,0.16) {$v_*$};
  \node[above] at (0.425,2.02) {$\iota$}; \node[above] at (1.275,2.02) {$\delta$};
  \node[above,sm] at (1.86,2.02) {$\delta_*$};
  \node[below] at (1.01,-0.05) {$[d_{p+1}]$};
  \draw[arr] (2.15,1.01) -- (3.05,1.01)
    node[midway,above,align=center,font=\scriptsize] {change\\[-2pt]of basis};
  % ---- new bases
  \begin{scope}[xshift=3.5cm]
    \fill[gray!18] (0,1.17) rectangle (0.85,2.02);
    \fill[orange!18] (0.85,0) rectangle (2.02,1.17);
    \draw (0,0) rectangle (2.02,2.02);
    \draw (0.85,0) -- (0.85,2.02); \draw (1.7,0) -- (1.7,2.02);
    \draw (0,1.17) -- (2.02,1.17); \draw (0,0.32) -- (2.02,0.32);
    \node at (0.425,1.595) {$I_n$}; \node at (1.275,1.595) {$0$}; \node[sm] at (1.86,1.595) {$0$};
    \node at (0.425,0.745) {$0$}; \node at (1.275,0.745) {$-ED$}; \node[sm] at (1.86,0.745) {$\mathbf 1$};
    \node[sm] at (0.425,0.16) {$0$}; \node[sm] at (1.275,0.16) {$\mathbf 1^{\!\top}$}; \node[sm] at (1.86,0.16) {$1$};
    \node[left] at (0,1.595) {$u'$}; \node[left] at (0,0.745) {$v$}; \node[left,sm] at (0,0.16) {$v_*$};
    \node[above] at (0.425,2.02) {$\iota$}; \node[above] at (1.275,2.02) {$\delta'$};
    \node[above,sm] at (1.86,2.02) {$\delta_*$};
    \node[below] at (1.01,-0.05) {new bases};
    \draw[arr] (2.15,1.01) -- (3.05,1.01)
      node[midway,above,align=center,font=\scriptsize] {cancel\\[-2pt]$I$};
  \end{scope}
  % ---- minimal presentation
  \begin{scope}[xshift=7.0cm]
    \fill[orange!18] (0,0) rectangle (1.17,1.17);
    \draw (0,0) rectangle (1.17,1.17);
    \draw (0.85,0) -- (0.85,1.17); \draw (0,0.32) -- (1.17,0.32);
    \node at (0.425,0.745) {$-ED$}; \node[sm] at (1.01,0.745) {$\mathbf 1$};
    \node[sm] at (0.425,0.16) {$\mathbf 1^{\!\top}$}; \node[sm] at (1.01,0.16) {$1$};
    \node[left] at (0,0.745) {$v$}; \node[left,sm] at (0,0.16) {$v_*$};
    \node[above] at (0.425,1.17) {$\delta'$}; \node[above,sm] at (1.01,1.17) {$\delta_*$};
    \node[below,align=center] at (0.585,-0.05) {minimal\\[-2pt]presentation};
  \end{scope}
  \node at (4.1,-1.874) {(b) cancelling the identity block};
\end{scope}
\end{tikzpicture}
\caption{The reduction in the proof of Theorem~\ref{thm:optimality}: (a)~grades of the generators and relations; (b)~cancelling the $I$ block leaves $-ED$ and an extra row and column of ones, which fix the scaling.}
\label{fig:hardness}
\end{figure}
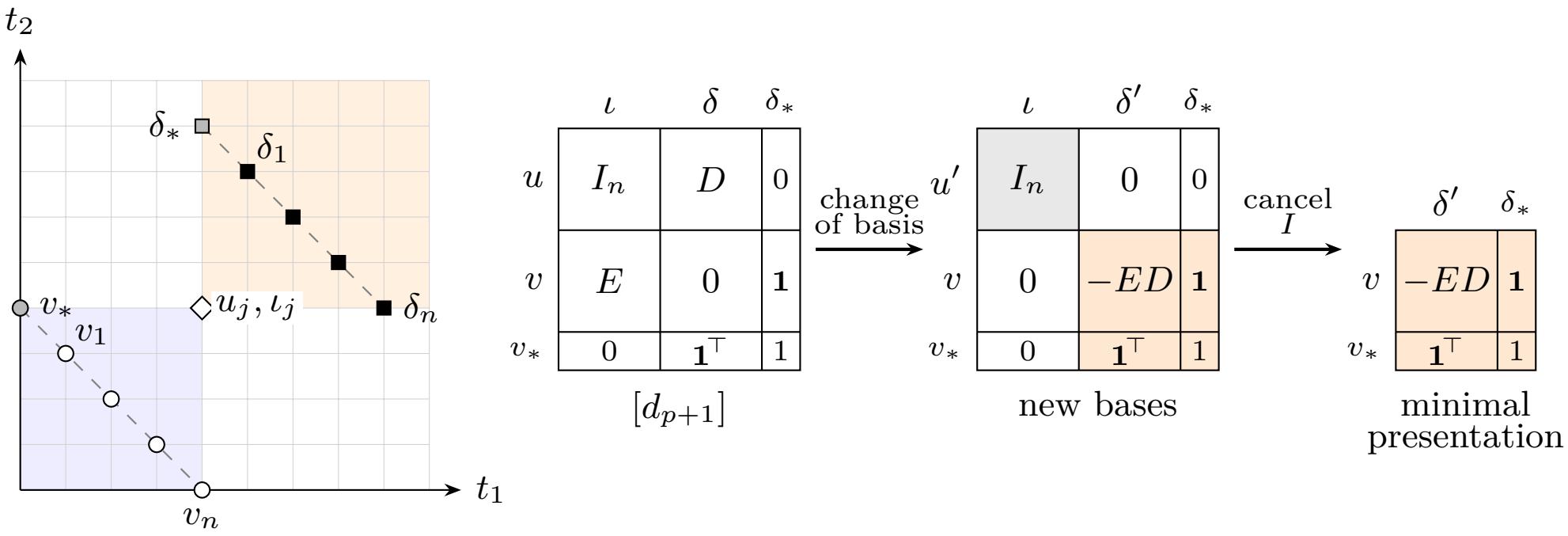
\begin{proof}
Let $E,D\in \field^{n\times n}$. We construct a free bigraded chain
complex $C$ concentrated in degrees $p+1$ and $p$. Choose bases
for $C_p$ and $C_{p+1}$ with the following grades (Figure~\ref{fig:hardness}):
\[
\begin{array}{c|c@{\qquad}c|c}
\text{Basis of }C_p & \text{Grade}
& \text{Basis of }C_{p+1} & \text{Grade}\\ \hline
u_j & (n,n) & \iota_j & (n,n)\\
v_i & (i,n-i) & \delta_\ell & (n+\ell,2n-\ell)\\
v_* & (0,n) & \delta_* & (n,2n)
\end{array}
\]
where $1\le i,j,\ell\le n$. In the row order $(u,v,v_*)$ and
column order $(\iota,\delta,\delta_*)$, define $d_{p+1}$ by the
field-coefficient matrix
\[
[d_{p+1}]
=
\begin{pmatrix}
I_n & D & 0\\
E & 0 & \mathbf 1\\
0 & \mathbf 1^{\!\top} & 1
\end{pmatrix},
\]
where $\mathbf 1$ is the column vector of $n$ ones.
Every nonzero entry has row grade at most its column grade, so
$d_{p+1}$ preserves grades. Since $d_p=0$, this matrix presents
$H_p(C)=\coker d_{p+1}$.

\smallskip
\noindent\textbf{Cancellation.}
In field-coefficient notation, make the graded basis changes
\[
u'_j=u_j+\sum_{i=1}^n E[i,j]v_i,
\qquad
\delta'_\ell=\delta_\ell-\sum_{j=1}^n D[j,\ell]\iota_j,
\]
where each sum is taken at the grade of its left-hand side.
Then $d_{p+1}(\iota_j)=u'_j$, and
\[
d_{p+1}(\delta'_\ell)
=v_*-\sum_{i=1}^n
       \left(\sum_{j=1}^n E[i,j] D[j,\ell]\right)v_i
=v_*-\sum_{i=1}^n(ED)[i,\ell]v_i.
\]
The last column still represents
$d_{p+1}(\delta_*)=v_*+\sum_{i=1}^n v_i$.
Cancelling the identity summand on the pairs $(\iota_j,u'_j)$
therefore gives the presentation matrix shown in
Figure~\ref{fig:hardness}:
\[
\Gamma=
\begin{pmatrix}
-ED & \mathbf 1\\
\mathbf 1^{\!\top} & 1
\end{pmatrix}.
\]

\smallskip
\noindent\textbf{Minimality.}
Every row grade of $\Gamma$ has coordinate sum $n$, and every column
grade has coordinate sum $3n$. Thus no row and column have the
same grade. Moreover, every column is nonzero, and the column
grades are pairwise incomparable. At the birth grade of any column,
no other column is available to generate it. Hence $\Gamma$ has neither
a redundant column nor a trivial row-column pair, so it is minimal.

\smallskip
\noindent\textbf{Recovery of the product.}
Let $\Gamma'$ be any minimal presentation matrix for $H_p(C)$.
The row grades of $\Gamma$ are pairwise incomparable, as are its column
grades. By Proposition~\ref{prop:presentation-rigidity}, after matching
rows and columns by grade, $\Gamma'$ is obtained from $\Gamma$ by rescaling
its rows and columns. Write $r_i$ and $c_\ell$ for the corresponding
nonzero scaling factors, using $*$ for the extra row and column.
Then
\[
\Gamma'[i,\ell] = -r_i(ED)[i,\ell]c_\ell,\qquad
\Gamma'[i,*] = r_i c_*,\qquad
\Gamma'[*,\ell] = r_*c_\ell,\qquad
\Gamma'[*,*] = r_*c_*.
\]
The last three entries are nonzero. Thus every product entry is
recovered exactly by
\[
(ED)[i,\ell]
=-\frac{\Gamma'[i,\ell]\Gamma'[*,*]}{\Gamma'[i,*]\Gamma'[*,\ell]}.
\]

Both nonzero chain modules have rank $2n+1$. Constructing the
input and recovering all $n^2$ product entries take $O(n^2)$
time in total. One call to the minimal-presentation algorithm
therefore gives the claimed bound.
\end{proof}

\begin{remark}
The construction applies to free bigraded chain complexes. Whether
the same bound holds when the input is required to arise from a
simplicial bifiltration remains open.
\end{remark}

Combining Theorems~\ref{thm:presentation-and-resolution-in-matmul-time} and \ref{thm:optimality}, we obtain:

\begin{theorem}
   Assume that matrix multiplication over a field $\field$ has optimal worst-case complexity $\Theta(n^\omega)$, where $2<\omega<2.373$. Then,
   a minimal presentation and resolution of homology with $\field$-coefficients induced by a free chain complex indexed by $\N^2$ and represented by boundary matrices of dimensions at most $n$
can be computed optimally in $\Theta(n^\omega)$ time.
\end{theorem}

\section{Experiments}
\label{sec:experiments}

We evaluate our \href{https://anonymous.4open.science/r/2Opres-7479/README.md}{\textcolor{blue}{C++ implementation}} for computing minimal presentations and resolutions over $\mathbb{F}_2$.
It uses sparse, left-to-right column reductions from \textsc{PHAT}~\cite{BKRW14}, rather than the matrix multiplication routines used for the theoretical bound.
For presentations, we compare against \textsc{mpfree}~\cite{Kerber2020FastMP,MPFREE}; for resolutions, we compare against \textsc{mpfree} and \textsc{2pac}~\cite{BLL23,2pac}.

Following~\cite{BLL23}, we construct function--Rips bifiltrations from samples of the $2$-sphere, $4$-sphere, $2$-torus, $4$-torus, and orthogonal group $O(3)$, together with the Dragon point cloud and a \emph{C.~elegans} dataset.
We use Euclidean distances for the point clouds and the provided shortest-path distances for \emph{C.~elegans}, with a Gaussian-kernel density estimate providing the second filtration parameter.
We consider homology degrees $p=1,2,3$; in the tables, $N$ denotes the number of vertices.
All implementations use the same underlying bifiltrations.
Chunk preprocessing and clearing are enabled for \textsc{mpfree}, and clearing and sparsification for \textsc{2pac}.
Enabling clearing had little effect on the measured performance of \textsc{mpfree}.
Our optimizations are described in Appendix~\ref{app:implementation-optimizations}.

Experiments ran on an AMD EPYC 7313 processor using GCC~11.5.0, with 128\,GiB allocated.
Each computation ran in a separate process using one CPU thread.
We report median computation times over three measured runs after one warm-up run, and the maximum whole-process peak resident set size (RSS) over the measured runs.
Times are in milliseconds and memory in GiB.
Speedup and RSS ratio are the competing implementation's time and RSS divided by ours.

Figures~\ref{tab:presentation-performance} and~\ref{tab:resolution-performance} report the results.
Compared with \textsc{mpfree}, our implementation is slower and uses more peak memory for $p=1$.
For $p=2,3$, presentation speedups range from $1.93$--$3.67\times$ and $0.95$--$8.43\times$, respectively; resolution speedups range from $1.91$--$3.39\times$ and $0.97$--$8.40\times$.
The implementations have similar times on the smaller Dragon input for $p=3$.
For both computations, our peak memory is lower on 25 of the 28 inputs with $p=2,3$.
Compared with \textsc{2pac}, our implementation is faster on 36 of 42 inputs.
For $p=1$, it is faster on every input except the larger Dragon input, with similar times on the smaller Dragon input.
For $p=2,3$, speedups range from $0.87$--$2.41\times$ and $0.93$--$2.05\times$, respectively.
Our peak memory is lower on 3 of the 14 inputs for $p=2$, but higher on every input for $p=3$.

\begin{figure}[htbp]
\centering
\scriptsize
\setlength{\tabcolsep}{3pt}
\caption{Minimal presentations. Times are in milliseconds and peak RSS in GiB.
Speedup and RSS ratio are competitor time and RSS divided by ours;
values above $1$ favor ours.
Here $p$ is the homology degree and $N$ the number of vertices.}
\label{tab:presentation-performance}
\resizebox{\linewidth}{!}{%
\begin{tabular}{lrr rr rrrr}
\toprule
Input & $p$ & $N$
& \multicolumn{2}{c}{Ours}
& \multicolumn{4}{c}{\textsc{mpfree}} \\
\cmidrule(lr){4-5}\cmidrule(lr){6-9}
& & & Time & RSS & Time & RSS & Speedup & RSS ratio \\
\midrule
2-torus & 1 & 188 & 4903.9 & 0.768 & 2730.4 & 0.464 & $0.56\times$ & $0.60\times$ \\
4-sphere & 1 & 188 & 6127.5 & 0.872 & 3145.3 & 0.463 & $0.51\times$ & $0.53\times$ \\
2-sphere & 1 & 188 & 5188.4 & 0.809 & 2985.6 & 0.478 & $0.58\times$ & $0.59\times$ \\
4-torus & 1 & 188 & 6753.6 & 0.901 & 4392.4 & 0.474 & $0.65\times$ & $0.53\times$ \\
$O(3)$ & 1 & 188 & 8784.8 & 1.077 & 4382.3 & 0.464 & $0.50\times$ & $0.43\times$ \\
Dragon & 1 & 188 & 3211.0 & 0.581 & 2795.7 & 0.491 & $0.87\times$ & $0.85\times$ \\
\emph{C. elegans} & 1 & 188 & 5535.6 & 0.831 & 2359.5 & 0.463 & $0.43\times$ & $0.56\times$ \\
\midrule
2-torus & 1 & 225 & 8875.9 & 1.322 & 5151.8 & 0.808 & $0.58\times$ & $0.61\times$ \\
4-sphere & 1 & 225 & 12082.5 & 1.612 & 6353.3 & 0.818 & $0.53\times$ & $0.51\times$ \\
2-sphere & 1 & 225 & 12432.1 & 1.725 & 6013.4 & 0.854 & $0.48\times$ & $0.50\times$ \\
4-torus & 1 & 225 & 13130.7 & 1.637 & 8504.0 & 0.859 & $0.65\times$ & $0.52\times$ \\
$O(3)$ & 1 & 225 & 24420.3 & 2.753 & 9940.3 & 0.829 & $0.41\times$ & $0.30\times$ \\
Dragon & 1 & 225 & 5582.9 & 0.982 & 5519.4 & 0.895 & $0.99\times$ & $0.91\times$ \\
\emph{C. elegans} & 1 & 225 & 11396.8 & 1.550 & 5255.0 & 0.759 & $0.46\times$ & $0.49\times$ \\
\midrule
2-torus & 2 & 100 & 3792.0 & 1.723 & 10879.4 & 2.037 & $2.87\times$ & $1.18\times$ \\
4-sphere & 2 & 100 & 6769.6 & 1.741 & 21337.6 & 2.646 & $3.15\times$ & $1.52\times$ \\
2-sphere & 2 & 100 & 5781.4 & 1.736 & 11595.4 & 2.081 & $2.01\times$ & $1.20\times$ \\
4-torus & 2 & 100 & 15137.1 & 1.877 & 43099.2 & 3.701 & $2.85\times$ & $1.97\times$ \\
$O(3)$ & 2 & 100 & 16404.0 & 2.001 & 33306.0 & 3.247 & $2.03\times$ & $1.62\times$ \\
Dragon & 2 & 100 & 3147.6 & 1.729 & 6927.7 & 1.780 & $2.20\times$ & $1.03\times$ \\
\emph{C. elegans} & 2 & 100 & 6213.1 & 1.735 & 11998.6 & 2.212 & $1.93\times$ & $1.28\times$ \\
\midrule
2-torus & 2 & 120 & 8795.2 & 3.558 & 26396.8 & 4.409 & $3.00\times$ & $1.24\times$ \\
4-sphere & 2 & 120 & 14964.2 & 3.588 & 54905.7 & 6.002 & $3.67\times$ & $1.67\times$ \\
2-sphere & 2 & 120 & 11814.9 & 3.578 & 26544.9 & 4.438 & $2.25\times$ & $1.24\times$ \\
4-torus & 2 & 120 & 36918.1 & 3.877 & 113933.4 & 8.270 & $3.09\times$ & $2.13\times$ \\
$O(3)$ & 2 & 120 & 34640.1 & 4.101 & 103948.4 & 7.836 & $3.00\times$ & $1.91\times$ \\
Dragon & 2 & 120 & 6756.5 & 3.563 & 16712.1 & 3.846 & $2.47\times$ & $1.08\times$ \\
\emph{C. elegans} & 2 & 120 & 11771.1 & 3.582 & 30627.1 & 4.894 & $2.60\times$ & $1.37\times$ \\
\midrule
2-torus & 3 & 56 & 3350.5 & 1.864 & 6114.1 & 1.910 & $1.82\times$ & $1.02\times$ \\
4-sphere & 3 & 56 & 4451.8 & 1.907 & 11062.1 & 2.246 & $2.48\times$ & $1.18\times$ \\
2-sphere & 3 & 56 & 3390.8 & 1.859 & 4025.2 & 1.755 & $1.19\times$ & $0.94\times$ \\
4-torus & 3 & 56 & 7054.4 & 2.028 & 42683.2 & 4.530 & $6.05\times$ & $2.23\times$ \\
$O(3)$ & 3 & 56 & 6736.2 & 1.968 & 13539.2 & 2.538 & $2.01\times$ & $1.29\times$ \\
Dragon & 3 & 56 & 3098.6 & 1.846 & 2958.9 & 1.654 & $0.95\times$ & $0.90\times$ \\
\emph{C. elegans} & 3 & 56 & 3533.7 & 1.879 & 6563.5 & 2.027 & $1.86\times$ & $1.08\times$ \\
\midrule
2-torus & 3 & 68 & 9366.7 & 4.892 & 22057.6 & 5.487 & $2.35\times$ & $1.12\times$ \\
4-sphere & 3 & 68 & 13747.8 & 5.035 & 48912.8 & 7.019 & $3.56\times$ & $1.39\times$ \\
2-sphere & 3 & 68 & 9669.7 & 4.898 & 15778.9 & 5.150 & $1.63\times$ & $1.05\times$ \\
4-torus & 3 & 68 & 20290.0 & 5.309 & 171080.4 & 13.869 & $8.43\times$ & $2.61\times$ \\
$O(3)$ & 3 & 68 & 19606.6 & 5.187 & 59336.9 & 8.162 & $3.03\times$ & $1.57\times$ \\
Dragon & 3 & 68 & 8482.6 & 4.832 & 9173.3 & 4.514 & $1.08\times$ & $0.93\times$ \\
\emph{C. elegans} & 3 & 68 & 9849.6 & 4.921 & 19935.1 & 5.534 & $2.02\times$ & $1.12\times$ \\
\bottomrule
\end{tabular}%
}
\end{figure}

\begin{figure}[htbp]
\centering
\scriptsize
\setlength{\tabcolsep}{3pt}
\caption{Minimal free resolutions, using the same reporting conventions
as Figure~\ref{tab:presentation-performance}.}
\label{tab:resolution-performance}
\resizebox{\linewidth}{!}{%
\begin{tabular}{lrr rr rrrr rrrr}
\toprule
Input & $p$ & $N$
& \multicolumn{2}{c}{Ours}
& \multicolumn{4}{c}{\textsc{mpfree}}
& \multicolumn{4}{c}{\textsc{2pac}} \\
\cmidrule(lr){4-5}\cmidrule(lr){6-9}\cmidrule(lr){10-13}
& & & Time & RSS
& Time & RSS & Speedup & RSS ratio
& Time & RSS & Speedup & RSS ratio \\
\midrule
2-torus & 1 & 188 & 5452.4 & 0.768 & 2728.4 & 0.463 & $0.50\times$ & $0.60\times$ & 29171.3 & 1.355 & $5.35\times$ & $1.76\times$ \\
4-sphere & 1 & 188 & 6853.9 & 0.873 & 3134.5 & 0.463 & $0.46\times$ & $0.53\times$ & 15517.7 & 0.851 & $2.26\times$ & $0.98\times$ \\
2-sphere & 1 & 188 & 5915.1 & 0.809 & 3006.9 & 0.478 & $0.51\times$ & $0.59\times$ & 19692.1 & 1.026 & $3.33\times$ & $1.27\times$ \\
4-torus & 1 & 188 & 7474.8 & 0.901 & 4383.0 & 0.474 & $0.59\times$ & $0.53\times$ & 296256.6 & 9.553 & $39.63\times$ & $10.60\times$ \\
$O(3)$ & 1 & 188 & 9943.3 & 1.170 & 4373.7 & 0.464 & $0.44\times$ & $0.40\times$ & 80435.6 & 2.460 & $8.09\times$ & $2.10\times$ \\
Dragon & 1 & 188 & 3251.7 & 0.581 & 2789.4 & 0.491 & $0.86\times$ & $0.85\times$ & 3341.4 & 0.528 & $1.03\times$ & $0.91\times$ \\
\emph{C. elegans} & 1 & 188 & 6061.5 & 0.831 & 2375.5 & 0.464 & $0.39\times$ & $0.56\times$ & 30784.4 & 1.552 & $5.08\times$ & $1.87\times$ \\
\midrule
2-torus & 1 & 225 & 10033.1 & 1.323 & 5163.5 & 0.808 & $0.51\times$ & $0.61\times$ & 69595.7 & 2.357 & $6.94\times$ & $1.78\times$ \\
4-sphere & 1 & 225 & 13715.4 & 1.651 & 6370.3 & 0.817 & $0.46\times$ & $0.49\times$ & 26047.0 & 1.297 & $1.90\times$ & $0.79\times$ \\
2-sphere & 1 & 225 & 14415.6 & 1.937 & 6054.0 & 0.855 & $0.42\times$ & $0.44\times$ & 18049.2 & 1.044 & $1.25\times$ & $0.54\times$ \\
4-torus & 1 & 225 & 14482.0 & 1.638 & 8482.9 & 0.859 & $0.59\times$ & $0.52\times$ & 824537.8 & 19.760 & $56.94\times$ & $12.07\times$ \\
$O(3)$ & 1 & 225 & 26934.0 & 3.451 & 9945.3 & 0.828 & $0.37\times$ & $0.24\times$ & 4709080.9 & 79.782 & $174.84\times$ & $23.12\times$ \\
Dragon & 1 & 225 & 5682.8 & 0.981 & 5511.0 & 0.895 & $0.97\times$ & $0.91\times$ & 3711.7 & 0.822 & $0.65\times$ & $0.84\times$ \\
\emph{C. elegans} & 1 & 225 & 12442.3 & 1.552 & 5253.8 & 0.759 & $0.42\times$ & $0.49\times$ & 282820.7 & 8.855 & $22.73\times$ & $5.70\times$ \\
\midrule
2-torus & 2 & 100 & 3788.9 & 1.723 & 10929.5 & 2.037 & $2.88\times$ & $1.18\times$ & 5325.7 & 1.601 & $1.41\times$ & $0.93\times$ \\
4-sphere & 2 & 100 & 7289.2 & 1.740 & 21431.6 & 2.646 & $2.94\times$ & $1.52\times$ & 6786.2 & 1.585 & $0.93\times$ & $0.91\times$ \\
2-sphere & 2 & 100 & 5772.2 & 1.736 & 11492.8 & 2.080 & $1.99\times$ & $1.20\times$ & 6731.2 & 1.615 & $1.17\times$ & $0.93\times$ \\
4-torus & 2 & 100 & 15547.4 & 1.877 & 43138.5 & 3.701 & $2.77\times$ & $1.97\times$ & 21310.4 & 2.116 & $1.37\times$ & $1.13\times$ \\
$O(3)$ & 2 & 100 & 17125.6 & 2.001 & 33286.1 & 3.246 & $1.94\times$ & $1.62\times$ & 30039.3 & 2.144 & $1.75\times$ & $1.07\times$ \\
Dragon & 2 & 100 & 3140.5 & 1.729 & 6978.4 & 1.780 & $2.22\times$ & $1.03\times$ & 4865.8 & 1.600 & $1.55\times$ & $0.93\times$ \\
\emph{C. elegans} & 2 & 100 & 6260.4 & 1.735 & 11953.9 & 2.211 & $1.91\times$ & $1.27\times$ & 5472.0 & 1.604 & $0.87\times$ & $0.92\times$ \\
\midrule
2-torus & 2 & 120 & 8890.0 & 3.558 & 26564.1 & 4.409 & $2.99\times$ & $1.24\times$ & 12891.6 & 3.276 & $1.45\times$ & $0.92\times$ \\
4-sphere & 2 & 120 & 16114.6 & 3.589 & 54600.0 & 6.003 & $3.39\times$ & $1.67\times$ & 14959.9 & 3.339 & $0.93\times$ & $0.93\times$ \\
2-sphere & 2 & 120 & 11883.7 & 3.578 & 26532.1 & 4.438 & $2.23\times$ & $1.24\times$ & 15897.5 & 3.338 & $1.34\times$ & $0.93\times$ \\
4-torus & 2 & 120 & 37772.8 & 3.878 & 113171.0 & 8.270 & $3.00\times$ & $2.13\times$ & 91199.1 & 4.015 & $2.41\times$ & $1.04\times$ \\
$O(3)$ & 2 & 120 & 36801.7 & 4.100 & 104134.5 & 7.836 & $2.83\times$ & $1.91\times$ & 37009.0 & 3.824 & $1.01\times$ & $0.93\times$ \\
Dragon & 2 & 120 & 6736.9 & 3.564 & 16682.6 & 3.846 & $2.48\times$ & $1.08\times$ & 11345.6 & 3.192 & $1.68\times$ & $0.90\times$ \\
\emph{C. elegans} & 2 & 120 & 11887.4 & 3.582 & 30613.8 & 4.894 & $2.58\times$ & $1.37\times$ & 12098.4 & 3.276 & $1.02\times$ & $0.91\times$ \\
\midrule
2-torus & 3 & 56 & 3358.5 & 1.865 & 6121.3 & 1.910 & $1.82\times$ & $1.02\times$ & 6228.6 & 1.670 & $1.85\times$ & $0.90\times$ \\
4-sphere & 3 & 56 & 4444.6 & 1.907 & 11053.0 & 2.246 & $2.49\times$ & $1.18\times$ & 6511.7 & 1.663 & $1.47\times$ & $0.87\times$ \\
2-sphere & 3 & 56 & 3381.4 & 1.859 & 4036.0 & 1.755 & $1.19\times$ & $0.94\times$ & 6309.5 & 1.686 & $1.87\times$ & $0.91\times$ \\
4-torus & 3 & 56 & 7094.9 & 2.027 & 42747.1 & 4.529 & $6.03\times$ & $2.23\times$ & 6591.7 & 1.718 & $0.93\times$ & $0.85\times$ \\
$O(3)$ & 3 & 56 & 6729.5 & 1.968 & 13515.2 & 2.538 & $2.01\times$ & $1.29\times$ & 6875.0 & 1.722 & $1.02\times$ & $0.88\times$ \\
Dragon & 3 & 56 & 3063.2 & 1.846 & 2961.7 & 1.654 & $0.97\times$ & $0.90\times$ & 5936.5 & 1.717 & $1.94\times$ & $0.93\times$ \\
\emph{C. elegans} & 3 & 56 & 3538.3 & 1.879 & 6664.1 & 2.027 & $1.88\times$ & $1.08\times$ & 5972.6 & 1.717 & $1.69\times$ & $0.91\times$ \\
\midrule
2-torus & 3 & 68 & 9321.9 & 4.892 & 22110.2 & 5.488 & $2.37\times$ & $1.12\times$ & 17900.3 & 4.689 & $1.92\times$ & $0.96\times$ \\
4-sphere & 3 & 68 & 13731.2 & 5.034 & 49494.1 & 7.019 & $3.60\times$ & $1.39\times$ & 18752.9 & 4.723 & $1.37\times$ & $0.94\times$ \\
2-sphere & 3 & 68 & 9659.5 & 4.897 & 15683.6 & 5.149 & $1.62\times$ & $1.05\times$ & 18298.8 & 4.778 & $1.89\times$ & $0.98\times$ \\
4-torus & 3 & 68 & 20406.6 & 5.309 & 171434.1 & 13.871 & $8.40\times$ & $2.61\times$ & 19406.8 & 4.820 & $0.95\times$ & $0.91\times$ \\
$O(3)$ & 3 & 68 & 19685.1 & 5.188 & 59314.2 & 8.162 & $3.01\times$ & $1.57\times$ & 20415.9 & 4.828 & $1.04\times$ & $0.93\times$ \\
Dragon & 3 & 68 & 8405.7 & 4.832 & 9169.8 & 4.514 & $1.09\times$ & $0.93\times$ & 17273.3 & 4.674 & $2.05\times$ & $0.97\times$ \\
\emph{C. elegans} & 3 & 68 & 9878.5 & 4.921 & 19754.4 & 5.534 & $2.00\times$ & $1.12\times$ & 17562.7 & 4.774 & $1.78\times$ & $0.97\times$ \\
\bottomrule
\end{tabular}%
}
\end{figure}
\noindent
{\bf Concluding remarks.} We have presented an optimal algorithm for computing a minimal presentation and a minimal resolution for the homology induced by an input
chain complex.
The algorithm implemented with standard 
matrix reductions performs competitively with the state-of-the-art software for the
problem. This research leads to the natural question whether and how the technique can be extended
to chain complexes indexed by $\N^d$, $d>2$.

\bibliography{lib}

\begin{thebibliography}{10}

\bibitem{BDKRS26}
Ulrich Bauer, Tamal~K. Dey, Michael Kerber, Florian Russold, and Matthias S{\"{o}}ls.
\newblock Fast free resolutions of bifiltered chain complexes.
\newblock In {\em 42nd International Symposium on Computational Geometry, SoCG 2026, New Brunswick, NJ, USA, June 2-5, 2026}, volume 367 of {\em LIPIcs}, pages 10:1--10:21. Schloss Dagstuhl - Leibniz-Zentrum f{\"{u}}r Informatik, 2026.
\newblock URL: \url{https://doi.org/10.4230/LIPIcs.SoCG.2026.10}.

\bibitem{BKR14}
Ulrich Bauer, Michael Kerber, and Jan Reininghaus.
\newblock Clear and compress: Computing persistent homology in chunks.
\newblock In {\em Topological Methods in Data Analysis and Visualization III, Theory, Algorithms, and Applications}, pages 103--117. Springer, 2014.
\newblock \href {https://doi.org/10.1007/978-3-319-04099-8\_7} {\path{doi:10.1007/978-3-319-04099-8\_7}}.

\bibitem{BKRW14}
Ulrich Bauer, Michael Kerber, Jan Reininghaus, and Hubert Wagner.
\newblock {PHAT} - persistent homology algorithms toolbox.
\newblock In {\em Mathematical Software - {ICMS} 2014 - 4th International Congress, Seoul, South Korea, August 5-9, 2014. Proceedings}, volume 8592 of {\em Lecture Notes in Computer Science}, pages 137--143. Springer, 2014.
\newblock \href {https://doi.org/10.1007/978-3-662-44199-2\_24} {\path{doi:10.1007/978-3-662-44199-2\_24}}.

\bibitem{BLL23}
Ulrich Bauer, Fabian Lenzen, and Michael Lesnick.
\newblock Efficient two-parameter persistence computation via cohomology.
\newblock In {\em 39th International Symposium on Computational Geometry, SoCG 2023, Dallas, Texas, USA, June 12-15, 2023}, volume 258 of {\em LIPIcs}, pages 15:1--15:17. Schloss Dagstuhl - Leibniz-Zentrum f{\"{u}}r Informatik, 2023.
\newblock \href {https://doi.org/10.4230/LIPICS.SOCG.2023.15} {\path{doi:10.4230/LIPICS.SOCG.2023.15}}.

\bibitem{BMGHKR24}
Ulrich Bauer, Talha~Bin Masood, Barbara Giunti, Guillaume Houry, Michael Kerber, and Abhishek Rathod.
\newblock Keeping it sparse: Computing persistent homology revisited.
\newblock {\em Comput. Geom. Topol.}, 3(1):6:1--6:26, 2024.
\newblock \href {https://doi.org/10.57717/CGT.V3I1.50} {\path{doi:10.57717/CGT.V3I1.50}}.

\bibitem{BOO25}
Magnus~Bakke Botnan, Steffen Oppermann, and Steve Oudot.
\newblock Signed barcodes for multi-parameter persistence via rank decompositions and rank-exact resolutions.
\newblock {\em Found. Comput. Math.}, 25(5):1815--1874, 2025.
\newblock URL: \url{https://doi.org/10.1007/s10208-024-09672-9}, \href {https://doi.org/10.1007/S10208-024-09672-9} {\path{doi:10.1007/S10208-024-09672-9}}.

\bibitem{chacholski2014combinatorialpresentationmultidimensionalpersistent}
Wojciech Chacholski, Martina Scolamiero, and Francesco Vaccarino.
\newblock Combinatorial presentation of multidimensional persistent homology, 2014.
\newblock URL: \url{https://arxiv.org/abs/1409.7936}, \href {https://arxiv.org/abs/1409.7936} {\path{arXiv:1409.7936}}.

\bibitem{deSMV11}
Vin de~Silva, Dmitriy Morozov, and Mikael Vejdemo-Johansson.
\newblock Dualities in persistent (co)homology.
\newblock {\em Inverse Problems}, 27(12):124003, 2011.
\newblock \href {https://doi.org/10.1088/0266-5611/27/12/124003} {\path{doi:10.1088/0266-5611/27/12/124003}}.

\bibitem{DJK25}
Tamal~K. Dey, Jan Jendrysiak, and Michael Kerber.
\newblock Decomposing multiparameter persistence modules.
\newblock In {\em 41st International Symposium on Computational Geometry, SoCG 2025}, volume 332 of {\em LIPIcs}, pages 41:1--41:19. Schloss Dagstuhl - Leibniz-Zentrum f{\"{u}}r Informatik, 2025.
\newblock URL: \url{https://doi.org/10.4230/LIPIcs.SoCG.2025.41}, \href {https://doi.org/10.4230/LIPICS.SOCG.2025.41} {\path{doi:10.4230/LIPICS.SOCG.2025.41}}.

\bibitem{DKM22}
Tamal~K Dey, Woojin Kim, and Facundo M{\'e}moli.
\newblock Computing generalized rank invariant for 2-parameter persistence modules via zigzag persistence and its applications.
\newblock {\em Discrete \& Computational Geometry}, 71(1):67--94, 2024.

\bibitem{DL26}
Tamal~K. Dey and Michael Lesnick.
\newblock Limit computation over posets via minimal initial functors, 2026.
\newblock URL: \url{https://arxiv.org/abs/2601.00209}, \href {https://arxiv.org/abs/2601.00209} {\path{arXiv:2601.00209}}.

\bibitem{DX22}
Tamal~K. Dey and Cheng Xin.
\newblock Generalized persistence algorithm for decomposing multiparameter persistence modules.
\newblock {\em J. Appl. Comput. Topol.}, 6(3):271--322, 2022.
\newblock URL: \url{https://doi.org/10.1007/s41468-022-00087-5}, \href {https://doi.org/10.1007/S41468-022-00087-5} {\path{doi:10.1007/S41468-022-00087-5}}.

\bibitem{edelsbrunner2002topological}
Edelsbrunner, Letscher, and Zomorodian.
\newblock Topological persistence and simplification.
\newblock {\em Discrete \& computational geometry}, 28:511--533, 2002.

\bibitem{edelsbrunner2010computational}
H.~Edelsbrunner and J.~Harer.
\newblock {\em Computational Topology: An Introduction}.
\newblock Applied Mathematics. American Mathematical Society, 2010.
\newblock URL: \url{https://books.google.at/books?id=MDXa6gFRZuIC}.

\bibitem{EP14}
Herbert Edelsbrunner and Salman Parsa.
\newblock On the computational complexity of betti numbers: Reductions from matrix rank.
\newblock In {\em Proceedings of the Twenty-Fifth Annual {ACM-SIAM} Symposium on Discrete Algorithms, {SODA} 2014, Portland, Oregon, USA, January 5-7, 2014}, pages 152--160. {SIAM}, 2014.
\newblock \href {https://doi.org/10.1137/1.9781611973402.11} {\path{doi:10.1137/1.9781611973402.11}}.

\bibitem{FK19}
Ulderico Fugacci and Michael Kerber.
\newblock Chunk reduction for multi-parameter persistent homology.
\newblock In {\em 35th International Symposium on Computational Geometry, SoCG 2019, Portland, Oregon, USA, June 18-21, 2019}, volume 129 of {\em LIPIcs}, pages 37:1--37:14. Schloss Dagstuhl - Leibniz-Zentrum f{\"{u}}r Informatik, 2019.
\newblock \href {https://doi.org/10.4230/LIPICS.SOCG.2019.37} {\path{doi:10.4230/LIPICS.SOCG.2019.37}}.

\bibitem{FKR23}
Ulderico Fugacci, Michael Kerber, and Alexander Rolle.
\newblock Compression for 2-parameter persistent homology.
\newblock {\em Comput. Geom.}, 109:101940, 2023.
\newblock URL: \url{https://doi.org/10.1016/j.comgeo.2022.101940}, \href {https://doi.org/10.1016/J.COMGEO.2022.101940} {\path{doi:10.1016/J.COMGEO.2022.101940}}.

\bibitem{MPFREE}
Michael Kerber.
\newblock Mpfree implementation.
\newblock https://bitbucket.org/mkerber/mpfree/src/master/, 2020.

\bibitem{Kerber2020FastMP}
Michael Kerber and Alexander Rolle.
\newblock Fast minimal presentations of bi-graded persistence modules.
\newblock In {\em Proceedings of the Symposium on Algorithm Engineering and Experiments, {ALENEX}}, pages 207--220. {SIAM}, 2021.
\newblock \href {https://doi.org/10.1137/1.9781611976472.16} {\path{doi:10.1137/1.9781611976472.16}}.

\bibitem{KM21}
Woojin Kim and Facundo M{\'{e}}moli.
\newblock Generalized persistence diagrams for persistence modules over posets.
\newblock {\em J. Appl. Comput. Topol.}, 5(4):533--581, 2021.
\newblock URL: \url{https://doi.org/10.1007/s41468-021-00075-1}, \href {https://doi.org/10.1007/S41468-021-00075-1} {\path{doi:10.1007/S41468-021-00075-1}}.

\bibitem{2pac}
Fabian Lenzen.
\newblock 2pac.
\newblock https://gitlab.com/flenzen/2pac, 2023.

\bibitem{lensickwright}
Michael Lesnick and Matthew Wright.
\newblock Computing minimal presentations and bigraded betti numbers of 2-parameter persistent homology.
\newblock {\em SIAM Journal on Applied Algebra and Geometry}, 6(2):267--298, 2022.
\newblock \href {https://arxiv.org/abs/https://doi.org/10.1137/20M1388425} {\path{arXiv:https://doi.org/10.1137/20M1388425}}, \href {https://doi.org/10.1137/20M1388425} {\path{doi:10.1137/20M1388425}}.

\bibitem{LS24}
David Loiseaux and Hannah Schreiber.
\newblock Multipers: Multiparameter persistence for machine learning.
\newblock {\em Journal of Open Source Software}, 9(103):6773, 2024.
\newblock \href {https://doi.org/10.21105/JOSS.06773} {\path{doi:10.21105/JOSS.06773}}.

\bibitem{MS25}
Dmitriy Morozov and Luis Scoccola.
\newblock Computing betti tables and minimal presentations of zero-dimensional persistent homology.
\newblock In {\em 41st International Symposium on Computational Geometry, SoCG 2025}, volume 332 of {\em LIPIcs}, pages 69:1--69:15. Schloss Dagstuhl - Leibniz-Zentrum f{\"{u}}r Informatik, 2025.
\newblock URL: \url{https://doi.org/10.4230/LIPIcs.SoCG.2025.69}, \href {https://doi.org/10.4230/LIPICS.SOCG.2025.69} {\path{doi:10.4230/LIPICS.SOCG.2025.69}}.

\bibitem{MorozS25}
Dmitriy Morozov and Primoz Skraba.
\newblock Persistent (co)homology in matrix multiplication time.
\newblock In {\em 41st International Symposium on Computational Geometry, SoCG 2025, Kanazawa, Japan, June 23-27, 2025}, volume 332 of {\em LIPIcs}, pages 68:1--68:16. Schloss Dagstuhl - Leibniz-Zentrum f{\"{u}}r Informatik, 2025.
\newblock URL: \url{https://doi.org/10.4230/LIPIcs.SoCG.2025.68}, \href {https://doi.org/10.4230/LIPICS.SOCG.2025.68} {\path{doi:10.4230/LIPICS.SOCG.2025.68}}.

\bibitem{OS24}
Steve Oudot and Luis Scoccola.
\newblock On the stability of multigraded betti numbers and hilbert functions.
\newblock {\em {SIAM} J. Appl. Algebra Geom.}, 8(1):54--88, 2024.
\newblock URL: \url{https://doi.org/10.1137/22m1489150}, \href {https://doi.org/10.1137/22M1489150} {\path{doi:10.1137/22M1489150}}.

\bibitem{Peeva2011}
Irena Peeva.
\newblock {\em Graded Syzygies}, volume~14 of {\em Algebra and Applications}.
\newblock Springer, London, 2011.
\newblock \href {https://doi.org/10.1007/978-0-85729-177-6} {\path{doi:10.1007/978-0-85729-177-6}}.

\bibitem{gudhi:urm}
The~GUDHI Project.
\newblock {\em GUDHI User and Reference Manual}.
\newblock GUDHI Editorial Board, 3.13.0 edition, 2026.
\newblock URL: \url{https://gudhi.inria.fr/doc/3.13.0/}.

\bibitem{zomorodian2004computing}
Afra Zomorodian and Gunnar Carlsson.
\newblock Computing persistent homology.
\newblock In {\em Proceedings of the twentieth annual symposium on Computational geometry}, pages 347--356, 2004.

\end{thebibliography}
\bibliographystyle{plainurl}

\subparagraph{AI Statement}
The ideas and most of the writing in this paper are by the authors.
ChatGPT~6 (Chat mode and Codex) was used to assist with prose (grammar checks, reformulations), mathematics (proof checking, suggestions for arguments), and implementation.
In particular, our idea of the lower bound was refined and made precise by ChatGPT~6.

\appendix

\section{{\sc MinPres} in matrix multiplication time}
\label{app:minpres-in-matmult}

The first part of {\sc MinPres}, removing redundant columns, has been shown to be done in matrix multiplication time.
The step (ii) of removing trivial column-row pairs in Algorithm~\ref{alg:presentation_minimization} is performed in cubic time, so it remains to show its implementation in matrix multiplication time.

We call step~(ii) in Algorithm~\ref{alg:presentation_minimization}
a \emph{semi-exhaustive reduction}.
By \emph{exhaustive reduction}, we mean processing columns
from left to right and using each nonzero column to clear
its pivot row in every later column.
Morozov and Skraba~\cite[Algorithms~2--3]{MorozS25}
compute the same output in $O((m+n)^\omega)$ field operations
for $\omega>2$, where the matrix has size $m\times n$.
Notice that a semi-exhaustive reduction is the same as an exhaustive reduction, where a column can only be added to the right if its pivot row has the same grade as the column at the time of the reduction.
As a result, performing an exhaustive reduction instead of a semi-exhaustive one can produce invalid column additions.
We observe a way to modify the matrix to protect against these invalid column additions, thus obtaining exactly the same reduction.

\begin{proposition}
\label{proposition:minpres-in-matrix-mult}
The problem of computing a semi-exhaustive reduction reduces to the problem of computing an exhaustive reduction, with at most quadratic overhead.
\end{proposition}

\begin{proof}
Let $A \in \field^{m\times n}$ be the matrix before step~(ii), with rows and columns ordered lexicographically by grade.
For each column $j$, add a dummy row $s_j$ of grade $\gr(j)$ whose only nonzero entry is $1$ in column $j$.
Order the rows of the resulting matrix $B \in \field^{(m+n)\times n}$ lexicographically by grade, placing dummy rows before original rows of the same grade and ordering equal-grade dummy rows by increasing column index.
Preserve the relative order of the original rows.

Let $\iota(i)$ denote the position in $B$ of original row $i$ of $A$, and let $s_j$ also denote the position of the dummy row corresponding to column $j$.
For the comparison, defer all row and column deletions in the semi-exhaustive reduction until the end, recording the cancelled pairs instead.
This does not change subsequent additions: a cancelled row is zero in every later column, and a cancelled column has already been processed.
Thus all row and column indices remain fixed.

We prove inductively that the two reductions perform the same column additions, including their coefficients.
At the beginning of the iteration for column $j$, the induction hypothesis gives
\[
B[\iota(i),k]=A[i,k]
\qquad
(1\leq i\leq m,\ 1\leq k\leq n)
\]
for the current matrices.
Both matrices remain graded, since the preceding additions coincide with those of the semi-exhaustive reduction.
These properties hold initially by construction.

Before column $j$ is processed, row $s_j$ still has its sole nonzero entry $1$ in column $j$: additions from earlier columns cannot change this row.
Furthermore, column $j$ is zero in every dummy row $s_k$ with $k>j$, while $s_k<s_j$ whenever $k<j$.
Consequently, $s_j$ is the last nonzero dummy row of column $j$.

There are two cases.
\begin{enumerate}
    \item[(i)]
    Column $j$ of $A$ has a pivot $\rho_j$ with $\gr(\rho_j)=\gr(j)$.
    The corresponding row $\iota(\rho_j)$ follows all dummy rows of this grade and is therefore also the pivot row of column $j$ in $B$.
    By the displayed equality, both reductions clear this row from exactly the same later columns, using the same coefficients.
    Record $(\rho_j,j)$ as a cancelled pair.
    
    \item[(ii)]
    Column $j$ of $A$ has no nonzero entry in a row of grade $\gr(j)$.
    By gradedness, all its nonzero entries have strictly smaller grades and precede $s_j$ in $B$.
    Hence column $j$ of $B$ has pivot $s_j$.
    This row is zero in every later column, so exhaustive reduction performs no additions from column $j$.
    The semi-exhaustive reduction likewise performs none.
\end{enumerate}
After exhaustive reduction, discard the dummy rows and,
for each recorded pair $(i,j)$, delete original row $i$
and column $j$.
When using the fast algorithm of Morozov and Skraba, these
pairs are identified after discarding the dummy rows by
checking whether each nonzero column has the same grade
as its pivot row.
The resulting matrix is exactly the output of the semi-exhaustive reduction of $A$.
The auxiliary matrix has $m+n$ rows and $n$ columns; constructing it and extracting the output take $O((m+n)^2)$ time.
\end{proof}

The exhaustive reduction takes $O((m+n)^\omega)$ field operations for $\omega > 2$, and the additional work takes $O((m+n)^2)$ time.
Together with step~(i), this establishes the matrix-multiplication-time bound for {\sc MinPres}.

\section{Minimality}
\label{sec:minimality}
\begin{lemma}[Graded Nakayama lemma~\cite{Peeva2011}]
Let $\mathfrak m=\langle t_1,t_2\rangle$ be the maximal ideal of $\field[t_1,t_2]$,
and $Q$ be a finitely generated bigraded $A$-module.
A collection of homogeneous elements generates $Q$ if and only if
their classes span $Q/\mathfrak m Q$ over $\field$. The collection is a
minimal homogeneous generating set if and only if these classes
form a $\field$-basis of $Q/\mathfrak m Q$.
\end{lemma}

\noindent\textbf{Minimality of the presentation.}
Write the final presentation as
\[
    F_1^{\min}\xrightarrow{\Pi_{\min}}
    F_0^{\min}\twoheadrightarrow M,
\]
and set $N=\im \Pi_{\min}$.
Since $[\Pi]_{\min}$ has no nonzero equal-grade entries, each
nonzero entry of the corresponding matrix over $A$ is a scalar
multiple of a monomial of positive degree. Hence
$N\subseteq\mathfrak m F_0^{\min}$, and
\[
    M/\mathfrak m M
    \cong F_0^{\min}/(N+\mathfrak m F_0^{\min})
    = F_0^{\min}/\mathfrak m F_0^{\min}.
\]
This isomorphism identifies the classes of the basis elements of
$F_0^{\min}$ with the classes of their images in $M$. By the graded
Nakayama lemma, these images form a minimal homogeneous generating
set of $M$.\\
By Theorem~\ref{thm:pivot-pairs}(ii), no column is redundant after Step~(i). Let \(\Pi'\colon F_1'\to F_0\) denote the map after Step (i). Then \(\ker\Pi'\subseteq\mathfrak m F_1'\). Indeed, a homogeneous kernel vector outside \(\mathfrak m F_1'\) would have a nonzero scalar coefficient on some column. Solving for that column would contradict the absence of redundant columns. Graded changes of basis preserve this inclusion, and each cancellation in Step (ii) removes an isomorphism summand with zero kernel.
Hence \(\ker\Pi_{\min}\subseteq\mathfrak m F_1^{\min}\). Thus
\[
    N/\mathfrak m N
    \cong F_1^{\min}/(\ker\Pi_{\min}+\mathfrak m F_1^{\min})
    = F_1^{\min}/\mathfrak m F_1^{\min}.
\]
Under this isomorphism, the classes of the basis elements of
$F_1^{\min}$ correspond to the classes of the relation columns in
$N/\mathfrak m N$.
The graded Nakayama lemma therefore gives a minimal homogeneous generating set of $N$.

Thus the rows and columns of $[\Pi]_{\min}$ give minimal homogeneous
generating sets for $M$ and its relation module $N$, respectively,
so $[\Pi]_{\min}$ is a minimal graded presentation of $M$.

\section{Optimizations}
\label{app:implementation-optimizations}

We use ordinary left-to-right reductions, with the ordering conventions of Algorithm~\ref{alg:kernel}.
The implementation combines presentation construction and minimization.
Instead of first constructing $[\Pi]$ with \textsc{HomPres}, we compute the cycle basis from $D_p$ and identify redundant relations using the kernel of the smaller matrix $Q$ described below.

\subsection{Projecting boundaries to cycle coordinates}

Write $D_p=[d_p]$ and $D_{p+1}=[d_{p+1}]$.
Reduce $D_p$ in lex order, obtaining $\widetilde D_p = D_p V$, and let $\mathcal Z$ index its zero columns.
The columns of $B=V[:,\mathcal Z]$ form a vector-space basis of $\ker D_p$.
Index these columns by $\mathcal Z$.
Since ordinary reduction never uses a zero reduced column to reduce another column,
\[
B[\mathcal Z,:]= I.
\]
The chain condition $D_p D_{p+1}=0$ gives a unique matrix $Q$ such that $D_{p+1} = B Q$.
Restricting to rows in $\mathcal Z$ therefore gives
\[
D_{p+1}[\mathcal Z,:] = I Q = Q.
\]
Thus the coefficients expressing each boundary in the basis $B$ are exactly its entries in the positive rows.
In particular, $\ker Q = \ker D_{p+1}$.

Since restriction to $\mathcal Z$ preserves the lex pivot and pivot coefficient of every cycle, reducing $Q$ and $D_{p+1}$ with lex-ordered rows and the same column order performs the same column additions.
Consequently, \textsc{Kernel} (Algorithm~\ref{alg:kernel}) returns the same graded kernel basis for $Q$ and $D_{p+1}$.

\subsection{Cancelling singleton relations}

Suppose $Q^j=e_i$ and $\gr(j)=\gr(i)$, where $\gr(i)$ is the grade of the original column $i$ of $D_p$.
Then $D_{p+1}=BQ$ gives
\[
D_{p+1}^j=B^i.
\]
Thus $B^i$ is itself a boundary available at grade
$\gr(i)$.
We delete column $j$ and row $i$ from $Q$, together with column $i$ from $B$.

To justify these deletions, first use boundary column $j$ to clear coordinate $i$ in every other boundary.
These additions respect grades: a nonzero coefficient in coordinate $i$ is an entry in original row $i$, so the corresponding boundary has grade at least $\gr(i)=\gr(j)$.
Since $Q^j=e_i$, clearing this coordinate changes no other row of $Q$.
After deleting row $i$ and column $j$, the result is therefore simply the corresponding submatrix of $Q$.

The singleton relation kills the cycle generator $B^i$, so we remove this generator together with the relation.
Indeed, any cycle $z$ can be replaced by the homologous cycle $z-z_iB^i$, which uses only the remaining columns of $B$.
This replacement preserves the grade bound: if $z_i\ne0$, then $z$ has grade at least $\gr(i)$, the grade at which $B^i$ is already a boundary.

We repeat whenever a new singleton satisfies the same grade condition.
After earlier cancellations, the equality with $B^i$ holds for the updated boundary, obtained by subtracting previously cancelled boundaries.
These updates preserve grades, so the same argument applies.
We also delete zero columns of $Q$, which represent zero relations.

\subsection{Skipping columns with equal lex and colex pivots}

Let $W$ record the column operations of the second reduction, so the resulting basis is $Z := BW$.
Columns $B^i$ with $\ilx(B^i)=\icx(B^i)=i$ are unchanged by this reduction and never used as reducers, since row $i$ is zero in every other column.
We omit these columns from the matrix passed to the reduction, avoiding their copying and row reordering, and set $W^i=e_i$.

\subsection{Cancelling trivial pairs before constructing the presentation}

The columns of $Q$ express the remaining boundaries in the basis $B$.
Let $P$ express those same boundaries in the basis $Z=BW$.
Therefore $BQ=BWP$.
Since the columns of $B$ are linearly independent, $Q=WP$.

If row $i$ of $W$ has only its diagonal entry $1$,
then
\[
Q[i,:]=P[i,:].
\]
Thus we know this row of $P$ without constructing $P$.
A nonzero entry $Q[i,j]$ with $\gr(j)=\deg_{\N^2}(Z^i)$ identifies a trivial column-row pair that we can cancel early.

For each such pair $(i,j)$, use column $j$ of $Q$ to clear row $i$ in the other relation columns.
Then delete row $i$ and column $j$ from $Q$, and row $i$ and column $i$ from $W$.
We test each subsequent pair in the updated matrix, using only the rows identified before these cancellations.

These are the same graded column operations that would cancel the selected pairs in $P$.
Indeed, a relation with a nonzero entry in row $i$ has grade at least $\deg_{\N^2}(Z^i)$, which equals the grade of the cancelling relation.
Applying the same column operations to $Q$ preserves $Q=WP$.
Once the selected rows are zero in the remaining relations, their removal preserves this equality with the corresponding rows and columns removed from $W$.
The retained matrix $W$ is still unit upper triangular, so the remaining presentation can later be computed as $P=W^{-1}Q$.
These cancellations reduce the sizes of $Q$ and $W$.
We postpone constructing $P$ until after deleting redundant relations as described below.

\subsection{Deleting redundant relations before constructing the presentation}

Since $Q=WP$ and $W$ is invertible, $\ker Q=\ker P$, with the same relation indices and grades.
We therefore apply \textsc{Kernel} (Algorithm~\ref{alg:kernel}) to $Q$ and delete redundant relations before constructing $P$.

Let $U$ denote the unit upper triangular transformation matrix of the first, lex-ordered reduction of $Q$, and write $\gr(j)=(x_j,y_j)$.
We record the column additions used to reduce each column $j$, postponing the corresponding additions in $U$.
Maintain a bound $b_j$, initially $y_j$, and update
\[
b_j\gets\max\{b_j,b_i\}
\]
whenever column $i$ is added to column $j$.
This bounds the second coordinates of the indices in the support of $U^j$, since an addition cannot introduce indices outside the union of the two supports.
Lex order already bounds their first coordinates by $x_j$.

If column $j$ reduces to zero and $b_j\le y_j$, every support grade of $U^j$ is at most $\gr(j)$.
We mark relation $j$ for deletion and discard its recorded additions without constructing $U^j$.
Otherwise, construct $U^j$ using the recorded additions.
In this case, if column $j$ was reduced to zero, check its support directly for $\ilx(U^j)=\icx(U^j)$ and mark relation $j$ if they agree.
This check can succeed when the bound test fails, because entries may cancel while the stored bound remains unchanged.

Both tests identify kernel vectors with $\ilx(U^j)=\icx(U^j)=j$.
Since $QU^j=0$ and $U[j,j]=1$, relation $j$ is expressed using other relations of grade at most $\gr(j)$.
Moreover, row $j$ is zero in every other kernel vector extracted from the first reduction.
Thus $U^j$ neither changes nor reduces another vector in the second reduction.
For each marked relation $j$, delete column $j$ from $Q$, discard its kernel vector $U^j$, and remove entry $j$ from every other kernel vector.

Reduce the remaining kernel vectors with colex-ordered rows and their inherited column order, without tracking another transformation matrix.
Delete any further redundant relations identified by equal lex and colex pivots, as in Algorithm~\ref{alg:presentation_minimization}.
For resolution computation, record the bigrades of the resulting kernel vectors, remove the kernel columns identifying redundant relations, and restrict the remaining columns to the retained relation rows.
Call this matrix $S$, keeping the recorded bigrades.

Finally, compute $P=W^{-1}Q$ using sparse column additions and the unit upper triangular structure of $W$.
Order its rows by their cycle grades and use the \textsc{mpfree} minimization routine~\cite{Kerber2020FastMP,MPFREE} to cancel the remaining trivial column-row pairs.

For resolution computation, delete the corresponding relation rows from $S$ to obtain $[\Pi_2]$, as justified in Theorem~\ref{thm:resolution-extraction}.
If only a presentation is requested, discard the computed kernel vectors after identifying the redundant relations.

\end{document}